\documentclass[11pt,a4paper]{amsart}
\usepackage[T1]{fontenc}
\usepackage{lmodern}
\usepackage[a4paper,textwidth=155mm,textheight=235mm,centering]{geometry}
\usepackage{microtype,mathtools,amssymb,tikz-cd,enumitem,xcolor,needspace}
\usepackage[colorlinks=true,linkcolor=blue!45!black,citecolor=blue!45!black,urlcolor=blue!45!black]{hyperref}
\hypersetup{pdftitle={Calabi--Yau dimension and Hochschild traces},pdfsubject={Smooth proper dg categories, Calabi--Yau structures, and topological Hochschild homology}}
\DeclareMicrotypeSet[expansion]{papertext}{encoding=T1,family={rm*,sf*},series=md*,size={normalsize,footnotesize,small,large}}
\UseMicrotypeSet[expansion]{papertext}
\setlist[enumerate,1]{label=\textup{(\roman*)},leftmargin=2em,itemsep=3pt,topsep=5pt}
\newtheorem{theorem}{Theorem}[section]
\newtheorem{proposition}[theorem]{Proposition}
\newtheorem{lemma}[theorem]{Lemma}
\newtheorem{corollary}[theorem]{Corollary}
\theoremstyle{definition}
\newtheorem{definition}[theorem]{Definition}
\theoremstyle{remark}
\newtheorem{remark}[theorem]{Remark}
\DeclareMathOperator{\Perf}{Perf}
\DeclareMathOperator{\HH}{HH}
\DeclareMathOperator{\THH}{THH}

\DeclareMathOperator{\HP}{HP}
\DeclareMathOperator{\Ext}{Ext}
\DeclareMathOperator{\End}{End}
\DeclareMathOperator{\Hom}{Hom}
\DeclareMathOperator{\RHom}{RHom}
\DeclareMathOperator{\Tr}{Tr}
\DeclareMathOperator{\Spec}{Spec}
\DeclareMathOperator{\wt}{wt}

\newcommand{\C}{\mathcal C}
\newcommand{\A}{\mathcal A}
\newcommand{\op}{\mathrm{op}}
\newcommand{\id}{\mathrm{id}}
\newcommand{\Z}{\mathbb Z}
\newcommand{\Sph}{\mathbb S}

\newcommand{\toptr}{\mathrm{top}}
\newcommand{\floor}[1]{\left\lfloor #1\right\rfloor}
\newcommand{\ceil}[1]{\left\lceil #1\right\rceil}
\numberwithin{equation}{section}
\title[Calabi--Yau dimension and Hochschild traces]{Calabi--Yau dimension and Hochschild traces}
\author{Christopher Brav}
\address{Shanghai Institute for Mathematics and Interdisciplinary Sciences, Shanghai 200433, China}
\email{brav@simis.cn} \urladdr{}

\author{Yuan Gao}
\address{School of Mathematics, Nanjing University, Nanjing, Jiangsu 210093, China}
\email{yuangao@nju.edu.cn} \urladdr{}

\author{Zhengfang Wang}
\address{School of Mathematics, Nanjing University, Nanjing, Jiangsu 210093, China}
\email{zhengfangw@nju.edu.cn} \urladdr{}
\date{}

\begin{document}
\begin{abstract}
Let $\C$ be a nonzero smooth proper dg category with a weak $d$-Calabi--Yau structure.
Over a field of characteristic zero, we prove that $d\ge0$ and that if $d=0$, then $\C$ is Morita equivalent to a finite-dimensional separable semisimple algebra.
In characteristic zero, Hochschild homology is supported in $[-d,d]$ and Hochschild cohomology in $[0,2d]$, with all four endpoint groups nonzero, and degree-zero Hochschild cohomology is finite \'etale.
Over a perfect field of characteristic $p>0$, degeneration of the noncommutative Hodge-to-de Rham spectral sequence gives $d\ge0$ and the same Morita classification by finite-dimensional separable semisimple algebras in dimension zero.
Under these hypotheses the support bounds and endpoint nonvanishing hold for $p>d$, and degree-zero Hochschild cohomology is finite \'etale for $p>2d-2$.

The characteristic-zero dimension and support results follow from a trace theorem: for a smooth proper dg category over a field of characteristic zero, the Hochschild trace vanishes on endomorphisms of negative degree and on nilpotent endomorphisms of degree zero.
We prove trace vanishing by noncommutative Deligne--Illusie methods, using results of To\"en, Kaledin, and Mathew.
For fractional Calabi--Yau structures in characteristic zero, we obtain nonnegative fractional dimension, the same classification in dimension zero, and bounds on Hochschild homology and cohomology.

Over any field, the tensor factors of a nonzero smooth proper weak Calabi--Yau category are smooth proper and weak Calabi--Yau, with dimensions adding to the dimension of the category.
In characteristic zero these dimensions are nonnegative.
We use Hochschild cohomology to prove geometric tensor indecomposability for various categories of perfect complexes.
\end{abstract}

\maketitle
\tableofcontents

\section{Introduction}\label{sec:introduction}

Let $X$ be a smooth proper variety of dimension $d$ with a trivialization of the canonical bundle, equivalently an identification of the Serre functor on $\Perf(X)$ with the shift functor $[d]$. More generally, for a proper dg category (one with perfect Hom-complexes), a weak Calabi--Yau structure of dimension $d$ is an identification of the Serre functor with the shift $[d]$. Accordingly, one can think of a weak Calabi--Yau structure as the analogue of an orientation for noncommutative spaces studied via their dg categories of `sheaves'.

Categories with Calabi--Yau structure arise naturally in a number of branches of mathematics, including algebraic geometry,
homotopy theory, symplectic geometry, and representation theory. When equipped with a cyclic refinement of the Calabi--Yau structure,
such categories play a central role in topological conformal field theory \cite[Theorem~A]{3} and in the construction of shifted symplectic structures on moduli spaces of objects \cite[Theorem~5.5(1)]{4}.

It is easy to give examples of proper Calabi--Yau structures of any integer dimension $d$. Indeed, given a proper dg algebra $R$, the trivial square-zero extension algebra $T=R^{*}[-d] \rtimes R$, where $R^{*}$ is the $k$-linear dual of $R$, viewed as its Serre bimodule, has an evident weak Calabi--Yau structure of dimension $d$.
The trace $T\to k[-d]$ given by $(\phi,a)\mapsto\phi(1_R)$ pairs the two summands perfectly, giving $T^{*}\simeq T[d]$ as bimodules (see Segal's cyclic completion \cite[\S~4, pp.~3262--3263, just before Theorem~4.2]{Segal08}).
For $R=k$ this gives the graded dual numbers with generator in degree $d$ \cite[Example~5.7]{6}.
Dually, for a smooth dg algebra $R$, Keller's $d$-Calabi--Yau completion produces a smooth dg algebra with a canonical Calabi--Yau structure of dimension $d$ \cite[Theorem~4.8]{Keller11}, \cite[Theorem~1.1]{Keller18}.
However, the first construction need not give a smooth dg algebra, nor the second a proper one.

Kuznetsov has conjectured that an admissible Calabi--Yau subcategory of the derived category of a smooth projective variety has nonnegative dimension and asked for a classification in dimensions zero and one \cite[Conjecture~5.6 and the discussion following Conjecture~5.8]{5}.
Elagin and Lunts introduced the lower and upper Serre dimensions and conjectured that the upper Serre dimension is nonnegative for every smooth proper dg category \cite[Conjecture~5.9]{6}.
When the Serre functor is a shift $[d]$, both dimensions equal $d$.

Can a nonzero smooth proper weak Calabi--Yau category have negative dimension?
We begin with the answer in characteristic zero, including the classification in dimension zero.

\subsection*{Calabi--Yau dimension}

Let $k$ be a field. We work with small $k$-linear dg categories and pass to their idempotent-complete pretriangulated envelopes.
For such a category $\C$, let $\Delta_\C$ be the diagonal bimodule and let $S_\C$ be its $k$-linear dual with the object variables exchanged.
A \emph{weak $d$-Calabi--Yau structure} is an isomorphism
\begin{equation}\label{eq:weak-cy-intro}
S_\C\simeq\Delta_\C[d]
\end{equation}
in the derived category of bimodules.
For smooth proper $\C$, the Serre bimodule $S_\C$ represents the Serre functor, and $\Delta_\C[d]$ represents the shift $[d]$.

We grade morphisms cohomologically and Hochschild chains homologically, so that $\HH_i(\C)=H^{-i}(\HH(\C))$.

\begin{theorem}[Calabi--Yau dimension in characteristic zero]\label{thm:dimension}
Let $k$ be a field of characteristic zero, and let $\C\ne0$ be a smooth proper $k$-linear dg category with a weak $d$-Calabi--Yau structure.
Then:
\begin{enumerate}[topsep=2pt,itemsep=1pt]
\item\label{itm:cy-charzero-dimension} $d\ge0$.
If $d=0$, there is a finite-dimensional separable semisimple $k$-algebra $B$ such that
\[
\Perf(\C)\simeq\Perf(B).
\]
Conversely, every such algebra gives a smooth proper category with a weak $0$-Calabi--Yau structure.
If $k$ is algebraically closed, the nonzero categories of dimension zero are precisely $\Perf(k^r)$ for $r\ge1$, up to Morita equivalence.
\item\label{itm:cy-charzero-support} The Hochschild groups satisfy
\[
\HH^q(\C)=0\quad\text{for }q\notin[0,2d],
\qquad
\HH_i(\C)=0\quad\text{for }i\notin[-d,d].
\]
The groups $\HH^0(\C)$, $\HH^{2d}(\C)$, $\HH_d(\C)$, and $\HH_{-d}(\C)$ are nonzero.
\end{enumerate}
\end{theorem}

The proof of the characteristic-zero theorem uses specialization to a sufficiently large prime.
The next theorem treats a fixed prime, assuming Hodge-to-de Rham degeneration over a perfect field.

\begin{theorem}[Calabi--Yau dimension in positive characteristic]\label{thm:cy-fixed-prime}
Let $\kappa$ be a perfect field of characteristic $p>0$, and let $\C\ne0$ be a smooth proper $\kappa$-linear dg category with a weak $d$-Calabi--Yau structure.
Suppose that the noncommutative Hodge-to-de Rham spectral sequence of $\C$ degenerates.
Then:
\begin{enumerate}[topsep=2pt,itemsep=1pt]
\item $d\ge0$.
If $d=0$, $\C$ is Morita equivalent to a finite-dimensional separable semisimple $\kappa$-algebra.
\item If $p>d$, then
\[
\HH^q(\C)=0\quad(q\notin[0,2d]),
\qquad
\HH_i(\C)=0\quad(i\notin[-d,d]).
\]
The groups $\HH^0(\C)$, $\HH^{2d}(\C)$, $\HH_d(\C)$, and $\HH_{-d}(\C)$ are nonzero.
\item If $p>2d-2$, the commutative algebra $\HH^0(\C)$ is finite \'etale over $\kappa$.
\end{enumerate}
\end{theorem}

Under the hypotheses of Theorem~\ref{thm:dimension}, $\HH^0(\C)$ is also finite \'etale over $k$ (Corollary~\ref{cor:cy-center}).

For a smooth proper Calabi--Yau variety of dimension $d$ in characteristic zero, the support intervals in Theorem~\ref{thm:dimension}\ref{itm:cy-charzero-support} follow from the Hochschild--Kostant--Rosenberg description.
Kuznetsov, Manivel, and Markushevich proved a related bound for connected admissible Calabi--Yau categories \cite[Lemma~2.11]{14}.
Their definition of connectedness includes the vanishing of negative Hochschild cohomology \cite[Remark~2.10]{14}.
In characteristic zero this vanishing follows from smoothness, properness, and the weak Calabi--Yau structure by Theorem~\ref{thm:dimension}\ref{itm:cy-charzero-support}.
Serre duality then gives the other bounds, and the identity of the diagonal accounts for nonvanishing at the endpoints.

\subsection*{The trace theorem}

The nonnegativity, classification, and support bounds in Theorem~\ref{thm:dimension} follow from a vanishing theorem for Hochschild traces.
A closed endomorphism of an object $X$ defines a Hochschild chain of length zero.
The induced map
\begin{equation}\label{eq:trace-intro}
\tau_X\colon\Ext^q_\C(X,X)\longrightarrow\HH_{-q}(\C)
\end{equation}
is the \emph{Hochschild trace}.
In degree zero it sends the identity to the Hochschild Chern character of $X$.

\Needspace{9\baselineskip}
\begin{theorem}[Trace vanishing]\label{thm:trace}
Let $\C$ be a smooth proper dg category over a field $k$ of characteristic zero, and let $X$ be an object of $\C$.
Then:
\begin{enumerate}
\item $\tau_X(f)=0$ for every $f\in\Ext^{-m}_\C(X,X)$ with $m>0$.
\item $\tau_X(f)=0$ for every nilpotent $f\in\End_{H^0(\C)}(X)$.
\end{enumerate}
\end{theorem}

In the second assertion, nilpotence means that a power of a closed representative is nullhomotopic.
We encode the representative and a chosen nullhomotopy in a dg algebra with two generators.

To prove Theorem~\ref{thm:dimension}\ref{itm:cy-charzero-dimension}, we use the functional on Hochschild homology supplied by the weak Calabi--Yau structure.
Its restriction along $\tau_X$ is the Serre trace (see~\cite[\S~2.1]{18}).
If $d<0$, Serre duality pairs the identity of a nonzero object with an endomorphism of degree $d$ and nonzero Serre trace, contradicting Theorem~\ref{thm:trace}(i).
If $d=0$, Theorem~\ref{thm:trace}(ii) implies that the Serre pairing annihilates the Jacobson radical of every degree-zero endomorphism algebra.
Nondegeneracy then makes these algebras semisimple, and the classification follows by decomposing a finite split generator and using properness.

To prove Theorem~\ref{thm:dimension}\ref{itm:cy-charzero-support}, we apply trace vanishing to the
diagonal $\Delta_\C\in\Perf(\C^\op\otimes_k\C)$. Namely, evaluation
of Hochschild cohomology at the diagonal gives the map
\begingroup
\postdisplaypenalty=10000
\[
\HH^*(\C^\op)\otimes_k\HH^*(\C)
\simeq \HH^*(\C^\op\otimes_k\C)
\longrightarrow
\Ext^*_{\Perf(\C^\op\otimes_k\C)}(\Delta_\C,\Delta_\C)
=\HH^*(\C).
\]
\endgroup
The composite sends $1\otimes\beta$ to $\beta$, so $\beta\mapsto1\otimes\beta$ is a section, where $1\in\HH^0(\C^\op)$ is the unit.

Any negative-degree endomorphism of the diagonal has zero
Hochschild trace. The section of the above evaluation map, together
with compatibility of the Hochschild trace with the cap action of
Hochschild cohomology on Hochschild homology and the factorization
of the Serre trace through the Hochschild trace, shows that any
such endomorphism pairs to zero with every endomorphism of
complementary degree. By nondegeneracy of the Serre pairing, there
can therefore be no nonzero negative-degree endomorphism of the
diagonal. In fact, the same argument shows that the Hochschild
trace of the diagonal is injective in every degree
(Lemma~\ref{lem:diagonal-injective}). Serre duality for the diagonal then gives the upper bound on
Hochschild cohomology, and the identification of Hochschild
cohomology with shifted Hochschild homology gives the bounds
on Hochschild homology.

\subsection*{Frobenius and Hochschild traces}

To prove Theorem~\ref{thm:trace}, we lift the Hochschild trace to topological Hochschild homology, denoted $\THH$.
The cyclic bar construction defining $\THH$ uses tensor products of spectra over the sphere spectrum \cite[Definition~III.2.3]{10} (see \cite[Construction~2.3]{9} for spectral categories).
Extension of scalars induces a natural comparison $\THH(\C)\to\HH(\C/k)$ \cite[Construction~2.6 and Remark~2.7]{9}.
The length-zero inclusion in the topological cyclic bar construction defines the topological Hochschild trace of $f$ in \eqref{eq:top-trace}.
Under the comparison map it goes to $\tau_X(f)$.

For each prime $p$, topological Hochschild homology supports
a cyclotomic Frobenius map
\[
\varphi_p\colon\THH(\C)\longrightarrow\THH(\C)^{tC_p},
\]
where the target is the Tate construction for the subgroup $C_p\subset S^1$ acting by restriction of the circle action on $\THH(\C)$ \cite[\S~III.2]{10}.

Suppose that the Hochschild trace $\tau_X(f)$ is nonzero for an endomorphism $f$ as in Theorem~\ref{thm:trace}.
We fix the degree of $f$ and, in degree zero, choose $n\ge2$ with $f^n=0$ in $\End_{H^0(\C)}(X)$.
Using To\"en's results on rings of definition \cite[Theorem~1 and property~F4]{11}, we spread the category, object, and endomorphism over a finitely generated subring $R\subset k$.
After localizing $R$, we have a common upper bound $M$ on the degrees of Hochschild homology of all field fibers.
In \S~\ref{sec:reduction} we use Kaledin's characteristic-zero degeneration theorem \cite[Theorem~5.4]{8}, conjectured by Kontsevich and Soibelman \cite[Conjecture~9.2, p.~187]{2}, to arrange, by localization, that the Hodge-to-de Rham spectral sequence degenerates on every such fiber.
A further localization ensures that the trace remains nonzero on all of them.
We can then choose a closed point of $\Spec R$ whose finite residue field $\kappa$ has sufficiently large characteristic $p$.
Write $\C_\kappa$, $X_\kappa$, and $f_\kappa$ for the specializations of the category, object, and endomorphism along $R\to\kappa$.

We realize $f_\kappa$ by an action of a dg algebra on $X_\kappa$ in which the generator $x$ acts by a representative of $f_\kappa$.
By naturality, the action functor takes the topological Hochschild trace of $x$ to that of $f_\kappa$.
If $f$ has degree $-m<0$, we use the free associative algebra $\kappa\langle x\rangle$, with $x$ closed of degree $-m$.
In degree zero we use
\[
\kappa\langle x,h\rangle,\qquad |x|=0,\quad |h|=-1,\quad dx=0,\quad dh=x^n.
\]
Here $h$ acts by the nullhomotopy of the $n$th power of the representative of $f_\kappa$ supplied by the specialization in \S~\ref{sec:reduction}.
Both algebras have nonnegative weight gradings, with $x$ in weight one and, in the second algebra, $h$ in weight $n$.
With the degree of $x$ and, in the nilpotent case, the exponent $n$ fixed, the connectivity of the weight-$p$ relative Hochschild complex tends to infinity with $p$ (Proposition~\ref{prop:weight-bound}).

Proposition~\ref{prop:charp} gives two ways to show that Frobenius kills the topological Hochschild trace.
In both, $N$ is an upper bound on the Hochschild homological degrees of the target.
The cyclotomic Frobenius sends the weight-one trace of $x$ into the Tate construction of the weight-$p$ summand, preserving homological degree (Proposition~\ref{lem:frobenius-weight}).

In the relative Hochschild argument, the weight-$p$ relative Hochschild complex of the source is concentrated in degrees strictly above $N$.
For the specialized target $\C_\kappa$, the source bound gives this separation at large $p$ with $N=M$.
The map from the weight-$p$ relative complex to $\HH(\C_\kappa/\kappa)$ is then $C_p$-equivariantly null (Lemma~\ref{lem:degree-separation}).
Its Tate construction kills the image of the Frobenius class in $\HH(\C_\kappa/\kappa)^{tC_p}$.
The comparison from $\THH(\C_\kappa)^{tC_p}$ to $\HH(\C_\kappa/\kappa)^{tC_p}$ is injective on homotopy groups (Lemma~\ref{lem:scalar-injective}), so the Frobenius image of the topological trace of $f_\kappa$ is zero.

The second argument uses absolute $\THH$.
The fiber of Frobenius on the target has no homotopy above degree $N-3$ (Lemma~\ref{lem:frobenius-fiber}).
For our source algebras the connectivity of the weight-$w$ summand of $\THH$ tends to infinity with $w$.
Using the cyclotomic $t$-structure of Antieau and Nikolaus \cite[Theorem~1 and Corollary~5]{AN21}, we show that the action induces a circle-equivariantly null map on all sufficiently high weights.
If the map from source weight $pw$ to the target is circle-equivariantly null, the map from source weight $w$ factors through the fiber of the target Frobenius.
If the source in weight $w$ is concentrated in degrees strictly above $N-3$, this factorization is null.
We descend from a sufficiently high weight $p^r$ to weight $p$ using this bound at each step.
Nullity in weight $p$ then kills the Frobenius image of the weight-one trace.

In either argument, the topological trace lies in the kernel of Frobenius on homotopy groups.
Mathew identifies this kernel with the $\sigma$-power torsion, where $\sigma\in\pi_2\THH(\kappa)$ is a B\"okstedt generator \cite[Theorem~2.9 and Proposition~2.15]{9}.
Degeneration of the noncommutative Hodge-to-de Rham spectral sequence makes the target's $\THH$ homotopy groups $\sigma$-torsion-free \cite[Proposition~3.4(2)]{9}.
The topological trace and its image in relative Hochschild homology therefore vanish.

In \S~\ref{sec:reduction} we use the absolute criterion with $N=M$ to obtain this contradiction on the chosen fiber and prove Theorem~\ref{thm:trace}.
This reduction to characteristic $p$ follows the strategy of Deligne and Illusie \cite{12}, adapted to noncommutative geometry by Kaledin \cite{7,8} and Mathew \cite{9}, using To\"en's results on rings of definition \cite{11}.
The absolute criterion also proves the fixed-prime result (Theorem~\ref{thm:charp-cy}).

To see how the bound $p>d$ arises, suppose that the lowest degree of nonzero Hochschild cohomology is $-m<0$.
A nonzero class in this degree, viewed as an endomorphism of the diagonal, has nonzero trace by Lemma~\ref{lem:diagonal-injective}.
By minimality of the degree it comes from an action of the square-zero algebra $\kappa[x]/(x^2)$ with $|x|=-m$ (Lemma~\ref{lem:lowest-square-zero}).
In weight $w>0$ its normalized Hochschild chains contain $w$ copies of $x$ and have bar length at least $w-1$, giving the lower bound $w(m+1)-1$ in $\THH$ (Lemma~\ref{lem:source-thh-connectivity}).
For the target $\Perf(\C^\op\otimes_\kappa\C)$, degeneration still holds and $N=2(d+m)$ by duality and the K\"unneth formula.
Nonvanishing of the trace therefore forces
\[
p(m+1)-1\le 2(d+m)-3.
\]
Since $m\ge1$, this implies $d\ge p$.
Thus if $p>d$, Hochschild cohomology vanishes in negative degrees.
Serre duality then gives the support intervals in Theorem~\ref{thm:cy-fixed-prime}(ii).

\subsection*{Fractional Calabi--Yau structures}

In Theorem~\ref{thm:dimension} the Serre functor is a shift.
More generally, a positive power of the Serre functor can be a shift.
For instance, if a smooth projective variety of dimension $d$ has canonical bundle of finite order $\ell$, its Serre functor satisfies $S^\ell\simeq[\ell d]$.
Other examples include derived categories of Dynkin quivers and residual categories of certain Fano hypersurfaces \cite{Keller13,5}.

For a nonzero smooth proper category $\C$, take powers of $S_\C$ under derived composition.
Suppose there is an isomorphism of bimodules in the derived category
\[
S_\C^q\simeq\Delta_\C[p],\qquad q>0,\quad p\in\Z.
\]
The ratio $\delta=p/q$ depends only on $\C$ and is called its fractional Calabi--Yau dimension (Definition~\ref{def:cy-structures}). Choosing $q>0$ minimal, the pair $(q,-p)$ is called the Serre period.

The lower and upper Serre dimensions of Elagin and Lunts both equal $\delta$, as we verify in \S~\ref{sec:fractional}.
Nonnegativity is known for finite-dimensional algebras of finite global dimension, viewed in degree zero \cite[Remark~5.10]{6}.
In characteristic zero, the following theorem proves the nonnegativity predicted by \cite[Conjecture~5.9]{6} for smooth proper dg categories satisfying a fractional Serre relation.

\begin{theorem}[Fractional Calabi--Yau dimension]\label{thm:fractional}
Let $k$ be a field of characteristic zero, and let $\C\ne0$ be a smooth proper $k$-linear dg category with an isomorphism $S_\C^q\simeq\Delta_\C[p]$ of bimodules, where $q>0$ and $p\in\Z$.
Put $\delta=p/q$.
Then the following assertions hold.
\begin{enumerate}
\item $\delta\ge0$.
Equality holds if and only if $\C$ is Morita equivalent to a finite-dimensional separable semisimple $k$-algebra. In this case $S_\C\simeq\Delta_\C$.
\item The Hochschild groups satisfy
\[
\HH^j(\C)=0\quad\text{for }j\notin[0,2\delta],
\qquad
\HH_i(\C)=0\quad\text{for }i\notin[-\delta,\delta].
\]
\item The commutative algebra $\HH^0(\C)$ is finite \'etale over $k$.
\end{enumerate}
\end{theorem}

The fractional dimension alone does not determine the Serre period.
We bound the degrees of morphisms from the diagonal to each power of the Serre bimodule.
On the lower boundary of this range, the dimension of the morphism space counts the number of geometric components on which the corresponding shifted power is the identity (Theorems~\ref{thm:serre-support} and~\ref{thm:serre-boundary}).
Here the geometric components are the summands cut out by the primitive idempotents of $\HH^0(\C_{\bar k})$ after base change to an algebraic closure $\bar k$ of $k$.
These spaces occur in the Serre algebras studied by Lin and Zhang \cite[\S~3]{LinZhang25} and in Lin's work on group actions and categorical reconstruction \cite{Lin26}.
We deduce both the bound and the criterion for detecting periods from trace vanishing.

In particular, if the fractional dimension is an integer $d$, then
\[
\C\text{ admits a weak }d\text{-Calabi--Yau structure}
\quad\Longleftrightarrow\quad
\dim_k\HH_{-d}(\C)=\dim_k\HH^0(\C)
\]
(Corollary~\ref{cor:cy-recognition}).
When $\HH^0(\C)=k$, the condition is simply $\HH_{-d}(\C)\ne0$.
If $\delta<1$, the support bound gives $\HH^j(\C)=0$ for $j\ge2$.
Thus every first-order deformation of $\C$ in the sense of Corollary~\ref{cor:small-fractional} is trivial.

To apply the dimension and support theorems for weak Calabi--Yau structures, we take a tensor power of $\C$ on which a shift of the Serre functor has finite order up to natural equivalence.
We realize this shifted functor as the generator of a coherent action of a larger cyclic group.
We use the theory of coherent group actions and equivariant Hochschild cohomology developed in \cite{BP23,BO23,Perry21}.
On a further tensor power of the category, we take the diagonal action. The Serre pairing then restricts to a perfect pairing on equivariant morphisms, giving the category of equivariant objects a weak Calabi--Yau structure of integral dimension.
The cyclic group acts on the graded spaces of morphisms from the identity to powers of the shifted functor.
After extending scalars to an algebraic closure, a nonzero eigenvector for the generator gives a nonzero invariant class on taking a suitable external tensor power.
This class gives a nonzero Hochschild cohomology class of the equivariant category (Lemma~\ref{lem:twisted-sector}).
The dimension and support theorems for weak Calabi--Yau structures applied to the equivariant category now give the fractional bounds. At the lower boundary we use reducedness of degree-zero Hochschild cohomology to detect equivalences.

\subsection*{Application to geometric tensor indecomposability}

If a product of smooth projective varieties over an algebraically closed field has trivial canonical bundle, then each factor has trivial canonical bundle, and their dimensions add.
For dg categories, we will show that if the external product of the Serre bimodules is a shifted diagonal, then each Serre bimodule is itself a shifted diagonal.
The dimension theorem then constrains the possible factors.

\Needspace{9\baselineskip}
\begin{theorem}[Tensor factors]\label{thm:tensor}
Let $k$ be a field of characteristic zero, and let $\C\ne0$ be a smooth proper weak $d$-Calabi--Yau dg category. Suppose that
\[
\C\simeq\mathcal A_1\otimes_k\cdots\otimes_k\mathcal A_r
\]
with every $\mathcal A_i$ nonzero. Then each $\mathcal A_i$ is smooth and proper and admits a weak $d_i$-Calabi--Yau structure for a unique integer $d_i\ge0$, with
\[
d_1+\cdots+d_r=d.
\]
If $\HH^0(\C)=k$, at most $d$ of the factors fail to be Morita equivalent to a finite-dimensional central simple $k$-algebra.
\end{theorem}

In fact, over an arbitrary field the factors are smooth proper and weak Calabi--Yau, and their dimensions add to $d$ (Theorem~\ref{thm:tensor-factors-general}).
For the remaining assertions one can replace the characteristic-zero hypothesis by the vanishing of $\HH^q(\C)$ for $q<0$.

Call a dg category $\C$ \emph{connected} if $\HH^0(\C)=k$.
By the K\"unneth formula, every tensor factor of a connected smooth proper category is connected.

\begin{definition}\label{def:geometric-tensor-indecomposability}
Over an algebraically closed field $k$, call a nonzero dg category $\C$ \emph{geometrically tensor indecomposable} if every Morita equivalence $\C\simeq\mathcal A\otimes_k\mathcal B$ with nonzero factors has one factor Morita equivalent to $k$.
Over an arbitrary field $k$, we impose this condition on $\C_{\bar k}$ over an algebraic closure $\bar k$ of $k$.
The factors need not be defined over $k$.
\end{definition}

To see why we pass to $\bar k$, let $D$ be a finite-dimensional central simple $k$-algebra that does not split over $k$. Then
\[
\Perf(D)\otimes_k\Perf(D^\op)\simeq\Perf(k).
\]
Neither factor is Morita equivalent to $k$, but both become Morita equivalent to $\bar k$ after extension of scalars.

The last assertion of Theorem~\ref{thm:tensor} follows from the classification in dimension zero.
A connected factor of dimension zero is Morita equivalent to a central simple algebra, hence to $k$ when the field is algebraically closed.
Over an algebraically closed field of characteristic zero, a nontrivial decomposition of a connected smooth proper weak Calabi--Yau category into two factors must therefore have both factors of positive dimension.
In dimension one this is impossible, so every such category is geometrically tensor indecomposable (Corollary~\ref{cor:tensor-one}).

The Hochschild support bounds of Theorem~\ref{thm:dimension}\ref{itm:cy-charzero-support} and the K\"unneth formula constrain the Hochschild groups of any two such factors.
Over $\mathbb C$, the dimensions of the Hochschild groups alone imply geometric tensor indecomposability for the categories of perfect complexes on projective K3 surfaces and on connected smooth projective threefolds with trivial canonical bundle and $H^1(\mathcal O)=0$.
They also imply geometric tensor indecomposability for the residual Calabi--Yau categories of smooth cubic fourfolds and sevenfolds (Corollaries~\ref{cor:tensor-k3}, \ref{cor:tensor-cubics}, and~\ref{cor:tensor-threefold}).

For a complex projective irreducible holomorphic symplectic manifold $X$, we also use the multiplication on Hochschild cohomology.
Applying our criterion to the Hochschild form of the Beauville--Bogomolov--Fujiki relation due to Huybrechts and Nieper-Wi{\ss}kirchen \cite[Lemma~4.8]{16}, we prove that $\Perf(X)$ is geometrically tensor indecomposable (Corollary~\ref{cor:tensor-ihs}).
These authors use the Hochschild ring to constrain geometric derived partners and their product decompositions \cite[Theorem~4.9 and Proposition~4.11]{16}.
Our conclusion applies to arbitrary $\mathbb C$-linear dg categories.
If $\Perf(X)\simeq\mathcal A\otimes_{\mathbb C}\mathcal B$ is a Morita equivalence with nonzero factors, one factor is Morita equivalent to $\mathbb C$.

\subsection*{Structure of the paper}

In \S~\ref{sec:cy} we use Serre duality and Hochschild invariants to deduce the dimension and support bounds and the dimension-zero classification in Theorem~\ref{thm:dimension} from trace vanishing.
In \S~\ref{sec:fractional} we construct cyclic Calabi--Yau covers, prove Theorem~\ref{thm:fractional} and the criterion for Serre periods, and deduce rigidity under first-order deformations in small fractional dimension.
The proof of Theorem~\ref{thm:trace} begins in \S~\ref{sec:sources} with the construction of the source algebras and the bounds on their Hochschild homology in each weight.
In \S~\ref{sec:positive-characteristic} we combine these bounds with the cyclotomic Frobenius and extension of scalars to obtain two criteria for trace vanishing.
We use the criterion in absolute $\THH$ to prove Theorem~\ref{thm:cy-fixed-prime}.
In \S~\ref{sec:reduction} we prove Theorem~\ref{thm:trace} by specializing a hypothetical nonzero trace to a fiber where degeneration holds and applying the same absolute criterion.
In \S~\ref{sec:indecomposability} we prove the tensor-factor theorem over an arbitrary field and apply Hochschild cohomology, first as a graded vector space and then as a ring, to the geometric examples above.

\subsection*{Conventions}

All categories and algebras are $\Z$-graded.
For a cochain complex, $V[d]^i=V^{i+d}$.
Unless stated otherwise, tensor products and Hom complexes are derived, and we choose explicit dg models to compute them.
After taking a tensor product of small categories we pass to perfect objects.

For objects $X,Y$ of a dg category $\C$, we write
\[
\Ext^i_\C(X,Y)=H^i\C(X,Y)=\Hom_{H^0(\C)}(X,Y[i]).
\]
We write $\End_\C(X)=\C(X,X)$ for the dg endomorphism algebra and $\End_{H^0(\C)}(X)=\Ext^0_\C(X,X)$ for its degree-zero cohomology algebra.
For dg modules, $\RHom$ denotes the derived morphism complex and $\Ext^i$ its $i$th cohomology.
When a dg module model is specified, $\End$ denotes its endomorphism dg algebra.
For a complex $V$ over a field $k$, $\Hom_k(V,k)$ is the complex of $k$-linear maps and computes its derived dual.

Functors between dg categories are understood as linear dg quasi-functors between their perfect envelopes.
Such a functor is represented by a bimodule whose value at each source object is quasi-isomorphic to a representable target module \cite[\S~4.2]{13}.
Equivalently, we use exact linear functors between the associated stable $\infty$-categories, with natural transformations and their higher homotopies taken in the corresponding functor categories.
Equivalences of perfect categories are Morita equivalences of their dg models.
Relations involving Serre functors are isomorphisms of their representing bimodules in the derived category.
A category is nonzero if its perfect category has a nonzero object.
When working with spectra, we write $HR$, or simply $R$, for the Eilenberg--Mac Lane $E_\infty$-ring of a commutative ring $R$.
A complex of $R$-modules is regarded as the corresponding $R$-module spectrum, with $\pi_i=H^{-i}$.
A spectrum or homological complex is $n$-connective if its homotopy or homology vanishes in degrees below $n$.

\subsection*{Acknowledgments and AI declaration}

This work is supported by the National Key R\&D Program of China (2024YFA1013803) and the National Natural Science Foundation of China  (No. 12371043).

The authors proposed the original approach and developed the strategy of the proof, including the key lemmas and propositions needed to establish the main trace vanishing theorem.
They used ChatGPT 6 Astra (OpenAI) in sustained discussions to study and adapt relevant methods, develop and examine some of the mathematical arguments, locate and check references, and refine the exposition.
The authors critically evaluated the suggestions and made substantial revisions and simplifications to the arguments and their presentation.
They revised the final content and take full responsibility for the mathematical content of the manuscript.

\section{Calabi--Yau structures and Hochschild traces}\label{sec:cy}

Here we deduce Theorem~\ref{thm:dimension} from trace vanishing, and in \S~\ref{sec:fractional} we deduce the fractional results from the same input. We prove trace vanishing in \S\S~\ref{sec:sources}--\ref{sec:reduction}.
Suppose that a nonzero smooth proper dg category over a field of characteristic zero has a weak Calabi--Yau structure.
Vanishing of traces in negative degrees forces its Calabi--Yau dimension to be nonnegative and bounds the support of its Hochschild homology and cohomology.
Vanishing of traces of nilpotents implies that degree-zero Hochschild cohomology is reduced and yields the classification in dimension zero.

\subsection{Serre functors and Calabi--Yau structures}\label{subsec:serre-structures}

Write $\C^e=\C^\op\otimes_k\C$.
With right-module conventions, the diagonal is $\Delta_\C(X,Y)=\C(Y,X)$, and its linear dual is $\Delta_\C^\vee(X,Y)=\Hom_k(\C(X,Y),k)$.
Properness means that each $\C(X,Y)$ is perfect over $k$, and smoothness means that $\Delta_\C$ is perfect over $\C^e$.

\begin{lemma}\label{lem:generator}
A smooth proper dg category has a finite split generator and is Morita equivalent to a smooth proper dg algebra.
\end{lemma}

\begin{proof}
Smoothness makes the diagonal perfect.
By \cite[Theorem~3.4 and Corollary~3.7]{13}, $\Delta_\C$ is therefore a direct summand in the derived category of a bimodule built from finitely many representable $\C^e$-modules by a finite sequence of shifts, finite direct sums, and mapping cones.
Write these representables as $\C(X_i,-)\otimes_k\C(-,Y_i)$.
Evaluation in the first variable at $X$ sends $\Delta_\C$ to $\C(-,X)$ and the representables to $\C(X_i,X)\otimes_k\C(-,Y_i)$.
It preserves shifts, finite sums, cones, and direct summands.
Since each $\C(X_i,X)$ is perfect over $k$ by properness, $\C(-,X)$ lies in the thick subcategory generated by the $\C(-,Y_i)$.
Thus $\bigoplus_iY_i$ is a split generator.
By \cite[Lemma~3.10]{13}, $\C$ is Morita equivalent to the endomorphism dg algebra of this generator.
\end{proof}

For a smooth proper category, the bimodule
\[
S_\C=\Delta_\C^\vee
\]
is perfect and invertible under derived composition and represents the Serre functor.
This follows from the dg algebra description in Lemma~\ref{lem:generator} and \cite[Theorems~4.2--4.5]{17}.
We use the same symbol for this functor when it is applied to objects.
For $r\in\Z$, the power $S_\C^r$ means its convolution power over $\C$, with $S_\C^0=\Delta_\C$ and negative powers formed from the inverse bimodule.

\begin{definition}\label{def:cy-structures}
A weak $d$-Calabi--Yau structure on a proper dg category is an isomorphism $\Delta_\C^\vee\simeq\Delta_\C[d]$ in the derived category of bimodules.
A nonzero smooth proper dg category is \emph{fractionally Calabi--Yau} if it admits a Serre relation
\begin{equation}\label{eq:fractional-serre}
S_\C^q\simeq\Delta_\C[p],\qquad q>0,
\end{equation}
for integers $p,q$.
Its \emph{fractional Calabi--Yau dimension} is $\delta=p/q$.
The relation \eqref{eq:fractional-serre} is required in the derived category of bimodules.
\end{definition}

To see that the fractional dimension is well defined, suppose a nonzero object of a proper $\Z$-graded category were isomorphic to a nontrivial shift of itself.
Iterating the isomorphism would give nonzero self-morphisms in infinitely many degrees, contrary to properness.
Given relations $S_\C^q\simeq\Delta_\C[p]$ and $S_\C^{q'}\simeq\Delta_\C[p']$, raising them to the $q'$th and $q$th powers, respectively, gives a shift period $pq'-p'q$.
This period must be zero, so both relations give the same fractional dimension, whether or not $(p,q)$ is coprime.

\subsection{Hochschild invariants}\label{subsec:hochschild-invariants}

Throughout this subsection, $\C$ is smooth and proper.
Hoch\-schild chains are the tensor trace of the diagonal, and
\[
\HH_i(\C)=H^{-i}(\HH(\C)),\qquad
\HH^t(\C)=\Ext^t_{\C^e}(\Delta_\C,\Delta_\C).
\]
These constructions are Morita invariant.
The Yoneda product makes $\HH^*(\C)$ a unital graded-commutative algebra \cite[\S\S~5.4--5.5]{13}, so $\HH^0(\C)$ is commutative.
Since $\Perf(\C^e)$ is proper and $\Delta_\C$ is perfect, its derived endomorphism complex has finite-dimensional total cohomology \cite[Lemma~3.2]{17}.
This cohomology is $\HH^*(\C)$.

Opposites and tensor products preserve smoothness and properness.
For a tensor product, the morphism complexes are tensor products of perfect $k$-complexes, and the diagonal is the external product of the two perfect diagonals.
Dualizing the morphism complexes also identifies the Serre bimodule of the tensor product with the external product of the Serre bimodules.

Let $\mathcal U$ and $\mathcal V$ be dg categories over $k$.
For perfect modules $P,P'$ over $\mathcal U$ and $Q,Q'$ over $\mathcal V$, write $P\boxtimes Q$ for the external tensor product over $k$.
There is a natural quasi-isomorphism
\begin{equation}\label{eq:external-hom}
\RHom_{\mathcal U}(P,P')\otimes_k\RHom_{\mathcal V}(Q,Q')
\simeq
\RHom_{\mathcal U\otimes_k\mathcal V}
       (P\boxtimes Q,P'\boxtimes Q').
\end{equation}
For representable modules this is the formula for morphisms in the tensor product of dg categories.
It extends to perfect modules by finite sums, shifts, cones, and retracts.
On cohomology the resulting graded K\"unneth isomorphism respects composition with the usual Koszul signs.

Applying \eqref{eq:external-hom} to the perfect diagonals of smooth categories $\mathcal A,\mathcal B$ gives the graded algebra isomorphism
\begin{equation}\label{eq:tensor-hh}
\HH^*(\mathcal A\otimes_k\mathcal B)
\simeq\HH^*(\mathcal A)\otimes_k\HH^*(\mathcal B).
\end{equation}
For a field extension $K/k$, write $\C_K=\C\otimes_k K$ and similarly for bimodules.
Derived Hom from a perfect bimodule commutes with field extension.
In particular, for perfect $P,Q$ we have
\[
\RHom_{\C^e}(P,Q)\otimes_k K
\simeq\RHom_{\C_K^e}(P_K,Q_K).
\]
Indeed, the base-change map is a quasi-isomorphism for representables, and the property passes to finite sums, shifts, cones, and retracts.
Dualizing the perfect morphism complexes of $\C$ commutes with field extension as well, so $(S_\C)_K\simeq S_{\C_K}$, compatibly with Serre powers.
It follows that the Hochschild groups used below commute with base change.
A faithful field extension detects their vanishing and detects whether a given bimodule map is an equivalence.

Tensor--Hom adjunction gives
\[
\RHom_{\C^e}(\Delta_\C,S_\C)\simeq\HH(\C)^\vee,
\]
and hence, with our homological convention,
\begin{equation}\label{eq:serre-hochschild}
\Ext^t_{\C^e}(\Delta_\C,S_\C)\simeq\HH_t(\C)^\vee.
\end{equation}
There is also Serre duality in the category of perfect bimodules.
For a smooth proper dg algebra model $A$, apply \cite[Theorem~4.3]{17} to $A^\op\otimes_k A$.
Under the bimodule interpretation, its Serre functor sends $M$ to $S_\C\otimes_\C M\otimes_\C S_\C$, and in particular sends the diagonal to $S_\C^2$.
Duality followed by cancellation of the invertible bimodule $S_\C^r$ therefore gives
\begin{equation}\label{eq:kernel-serre-duality}
\Ext^t_{\C^e}(\Delta_\C,S_\C^r)^\vee
\simeq\Ext^{-t}_{\C^e}(S_\C^r,S_\C^2)
\simeq\Ext^{-t}_{\C^e}(\Delta_\C,S_\C^{2-r}).
\end{equation}
Since the diagonal and the Serre bimodule are both perfect, \eqref{eq:serre-hochschild} implies that $\HH_*(\C)$ too is finite-dimensional in total.

If $\C$ has a weak $d$-Calabi--Yau structure, substituting $S_\C\simeq\Delta_\C[d]$ into \eqref{eq:kernel-serre-duality} with $r=0$ gives
\begin{equation}\label{eq:hh-serre}
\HH^q(\C)^\vee\simeq\HH^{2d-q}(\C).
\end{equation}
The same substitution in \eqref{eq:serre-hochschild} gives
\begin{equation}\label{eq:CY-HH-comparison}
\HH_i(\C)^\vee\simeq\HH^{i+d}(\C).
\end{equation}
These identities hold over a field of any characteristic and require no vanishing hypothesis on Hochschild cohomology.

Primitive idempotents in the degree-zero center split the category even when the center has nilpotents.

\begin{lemma}\label{lem:central-decomposition}
Let $\C$ be a smooth proper dg category over a field $k$.
The primitive idempotents of the finite-dimensional commutative algebra $\HH^0(\C)$ give a finite orthogonal decomposition
\[
\C\simeq\bigoplus_i\C_i
\]
in the Morita sense, with each $\C_i$ nonzero, smooth, and proper.
The algebra $\HH^0(\C_i)$ is the corresponding local factor of $\HH^0(\C)$, so each diagonal $\Delta_{\C_i}$ is indecomposable.
The Serre functor preserves these summands, and its bimodule and powers restrict to their Serre bimodules and powers.
\end{lemma}

\begin{proof}
An idempotent $e\in\HH^0(\C)$ splits the diagonal in $\Perf(\C^e)$.
In the bimodule description of functors \cite[Theorem~4.6]{13}, tensoring with the two summands defines projection quasi-functors.
On representables their values are retracts of representables, so objects of the perfect envelope represent these values.
Thus every object splits as $X\simeq X_1\oplus X_0$, with $e$ acting as the identity on $X_1$ and as zero on $X_0$.
For every $m\in\Z$ and $h\in\Ext^m_\C(X_1,Y_0)$, naturality gives
\[
h=h\,e_{X_1}=e_{Y_0}\,h=0.
\]
Interchanging the summands gives the same vanishing in the other direction.
The resulting full dg subcategories are therefore orthogonal and decompose the category up to Morita equivalence.
The morphism complexes and the diagonal restrict to the corresponding complexes and diagonal on each summand, so each summand is smooth and proper.
Every nonzero summand of the diagonal acts nontrivially on some representable, since evaluation on all representables detects acyclicity.
Applying the construction to the primitive idempotents yields the finite decomposition.
The diagonal endomorphism algebras of its summands are precisely the local factors of $\HH^0(\C)$, which proves indecomposability of the diagonals.
Finally, if $X$ lies in one summand, Serre duality makes $S_\C X$ orthogonal to every other summand.
The inverse Serre functor preserves each summand by the same argument.
The restricted Serre kernels and their powers therefore represent the corresponding functors on each summand.
\end{proof}

\subsection{The Serre trace}

The Hochschild trace \eqref{eq:trace-intro} comes from including the length-zero chains at $X$, an inclusion natural in dg functors and compatible with extension of scalars.
For the action of Hochschild cochains, let $z\in\HH^s(\C)$ and write $z_X\in\Ext^s_\C(X,X)$ for its evaluation at $X$.
Then
\begin{equation}\label{eq:cap-trace}
\tau_X(z_X\alpha)=z\cap\tau_X(\alpha),
\qquad \alpha\in\Ext^q_\C(X,X).
\end{equation}
Both sides lie in $\HH_{-s-q}(\C)$.
On the two-sided bar resolution, the cap action applies the cochain to the diagonal before taking its tensor trace.
Restricting this coherent action to the length-zero term at $X$ gives $z_X\alpha$, as claimed.

\begin{lemma}\label{lem:cy-functional}
A weak $d$-Calabi--Yau structure on a proper dg category $\C$ determines a functional
\[
t_\C\colon\HH_{-d}(\C)\longrightarrow k
\]
such that $t_\C(\tau_X(\alpha))=\Tr_X(\alpha)$ for $\alpha\in\Ext^d_\C(X,X)$, where $\Tr_X$ is the associated Serre trace. If $X\ne0$, some such $\alpha$ has nonzero trace.
\end{lemma}

\begin{proof}
Inverting \eqref{eq:weak-cy-intro} and shifting by $-d$ gives a bimodule map $\Delta_\C\to\Delta_\C^\vee[-d]$.
By tensor--Hom adjunction this is a functional
\[
\HH(\C)\longrightarrow k[-d].
\]
The chosen weak Calabi--Yau structure induces an isomorphism $\Ext^d_\C(X,X)\simeq\End_{H^0(\C)}(X)^\vee$.
On the length-zero term at $X$, the Hochschild functional evaluates the linear form corresponding to $\alpha$ at $1_X$.
By definition, this value is the Serre trace $\Tr_X(\alpha)$ \cite[\S~2.1]{18}.
If $X\ne0$, then $1_X\ne0$.
Choose a linear form on $\End_{H^0(\C)}(X)$ that is nonzero on $1_X$.
Its corresponding class $\alpha$ has nonzero Serre trace.
\end{proof}

\subsection{Calabi--Yau dimension}

The weak and fractional Calabi--Yau classifications in dimension zero both use the following observation about semisimplicity of degree-zero endomorphism algebras.

\begin{lemma}\label{lem:semisimple-endomorphisms}
Let $\C\ne0$ be a smooth proper dg category over a perfect field $k$.
Suppose that $\End_{H^0(\C)}(X)$ is semisimple for every object $X$.
Then $\C$ is Morita equivalent to a finite-dimensional separable semisimple $k$-algebra.
If $k$ is algebraically closed, it is Morita equivalent to $k^r$ for some $r\ge1$.
\end{lemma}

\begin{proof}
The Hom-finite idempotent-complete category $H^0(\C)$ is Krull--Schmidt.
The endomorphism algebra of an indecomposable object is a semisimple algebra with no nontrivial idempotent, hence a division algebra.
Let $X,Y$ be indecomposable, and consider the primitive idempotents of the semisimple algebra $\End_{H^0(\C)}(X\oplus Y[i])$ given by the two projections.
If the two idempotents lie in different simple blocks, the corner between them is zero.
If they lie in the same matrix block over a division algebra, each nonzero element of the corner defines an isomorphism between the corresponding simple summands.
Thus every nonzero morphism $X\to Y[i]$ is an isomorphism.

An isomorphism $X\simeq X[i]$ with $X\ne0$ and $i\ne0$ would, by iteration, contradict properness.
Thus distinct shift orbits of indecomposables are orthogonal in all degrees, and an indecomposable has self-morphisms only in degree zero.

Decompose a finite split generator from Lemma~\ref{lem:generator} into indecomposables, and choose one representative $P_j$ from each shift orbit among its summands. Their finite direct sum $P=\bigoplus_{j=1}^rP_j$ is still a split generator, with
\[
\Hom_{H^0(\C)}(P_j,P_\ell[i])=0\quad\text{unless }j=\ell\text{ and }i=0.
\]
The dg algebra $A=\End_\C(P)$ therefore has cohomology only in degree zero, and
\[
H^0(A)=B=\prod_{j=1}^r\End_{H^0(\C)}(P_j)
\]
is a product of finite-dimensional division algebras. The multiplicative smart truncation gives quasi-isomorphisms of dg algebras
\[
A\longleftarrow\tau_{\le0}A\longrightarrow H^0(A).
\]
Here $\tau_{\le0}A$ has $A^i$ in negative degrees and $\ker(d\colon A^0\to A^1)$ in degree zero. It follows that $\Perf(\C)\simeq\Perf(B)$.

Each simple factor is central simple over its center, which is a finite separable extension of $k$ because $k$ is perfect.
Thus $B$ is separable over $k$.
If $k$ is algebraically closed, each division algebra above is $k$ and $B=k^r$ with $r\ge1$.

\end{proof}

\begin{proof}[Proof of Theorem~\ref{thm:dimension}\ref{itm:cy-charzero-dimension}, assuming Theorem~\ref{thm:trace}]
Choose a nonzero object $X$. If $d<0$, Lemma~\ref{lem:cy-functional} gives $\alpha\in\Ext^d_\C(X,X)$ with $\tau_X(\alpha)\ne0$, contradicting Theorem~\ref{thm:trace}(i). Hence $d\ge0$.

Assume now that $d=0$. For every object $X$, the finite-dimensional algebra $B_X=\End_{H^0(\C)}(X)$ has the nondegenerate pairing
\[
B_X\otimes_k B_X\longrightarrow k,\qquad (a,b)\longmapsto\Tr_X(ab).
\]
Let $J_X$ be its Jacobson radical.
For $a\in J_X$ and $b\in B_X$, the product $ab$ belongs to the nilpotent ideal $J_X$.
Theorem~\ref{thm:trace}(ii) and Lemma~\ref{lem:cy-functional} therefore give $\Tr_X(ab)=0$.
By nondegeneracy, $a=0$.
Thus every $B_X$ is semisimple, and the classification follows from Lemma~\ref{lem:semisimple-endomorphisms}.

Conversely, let $B$ be a finite-dimensional separable semisimple $k$-algebra.
Finite dimensionality gives properness, and separability makes $B$ projective over its enveloping algebra, hence smooth.
Pair $a,b\in B$ by the $k$-linear trace of the map $B\to B$, $x\mapsto abx$.
Cyclicity of the trace gives symmetry, and associativity of multiplication gives associativity of the form.
To check nondegeneracy, extend scalars to an algebraic closure $\overline{k}$, where $B\otimes_k\overline{k}$ is a finite product of matrix algebras.
On each factor $M_n(\overline{k})$, the form is $n$ times the usual matrix trace pairing.
Since $k$ has characteristic zero, $n$ is nonzero, and this form is nondegenerate.
Thus $B^\vee\simeq B$ as bimodules, which gives a weak $0$-Calabi--Yau structure.
\end{proof}

\subsection{Hochschild support}

By smoothness, the diagonal is a perfect bimodule, so we may apply the trace theorem to it.
To deduce vanishing of Hochschild cohomology, we first show that the Hochschild trace of the diagonal is injective.

\begin{lemma}\label{lem:diagonal-injective}
Let $\C$ be smooth, proper, and weakly $d$-Calabi--Yau over a field.
For every integer $q$, the map
\[
\tau_{\Delta_\C}\colon
\HH^q(\C)=\Ext^q_{\Perf(\C^\op\otimes_k\C)}(\Delta_\C,\Delta_\C)
\longrightarrow\HH_{-q}(\Perf(\C^\op\otimes_k\C))
\]
is injective.
\end{lemma}

\begin{proof}
Interchanging the two variables in the given bimodule isomorphism $\Delta_\C^\vee\simeq\Delta_\C[d]$ gives $\Delta_{\C^\op}^\vee\simeq\Delta_{\C^\op}[d]$.
The external product of these isomorphisms makes $\Perf(\C^\op\otimes_k\C)$ weakly $2d$-Calabi--Yau.

Evaluation at the diagonal gives a map
\[
\HH^*(\Perf(\C^\op\otimes_k\C))\longrightarrow\Ext^*_{\Perf(\C^\op\otimes_k\C)}(\Delta_\C,\Delta_\C)=\HH^*(\C).
\]
It has a section $\beta\mapsto1\otimes\beta$ given by the external product of Hochschild cochains. Indeed, the action of $1\otimes\beta$ on the identity bimodule identifies with $\beta$ under the unit isomorphism $\Delta_\C\otimes_\C\Delta_\C\simeq\Delta_\C$.

For $0\ne\alpha\in\HH^q(\C)$, Serre duality for the object $\Delta_\C$ supplies $\beta\in\HH^{2d-q}(\C)$ with $\Tr_{\Delta_\C}(\beta\alpha)\ne0$.
Applying \eqref{eq:cap-trace} in $\Perf(\C^\op\otimes_k\C)$ and then Lemma~\ref{lem:cy-functional} gives
\[
\Tr_{\Delta_\C}(\beta\alpha)
=t_{\Perf(\C^\op\otimes_k\C)}\bigl((1\otimes\beta)\cap\tau_{\Delta_\C}(\alpha)\bigr).
\]
Since the left side is nonzero, $\tau_{\Delta_\C}(\alpha)\ne0$.
\end{proof}

\begin{proof}[Proof of Theorem~\ref{thm:dimension}\ref{itm:cy-charzero-support}, assuming Theorem~\ref{thm:trace}]
The category $\Perf(\C^\op\otimes_k\C)$ is smooth and proper.
For $q<0$, Theorem~\ref{thm:trace}(i) says that the trace of every degree-$q$ endomorphism of $\Delta_\C\in\Perf(\C^\op\otimes_k\C)$ vanishes.
By Lemma~\ref{lem:diagonal-injective}, $\HH^q(\C)=0$.
By the duality \eqref{eq:hh-serre}, these groups also vanish for $q>2d$.
Since $\C\ne0$, the identity of the diagonal is nonzero in $\HH^0(\C)$.
Equation~\eqref{eq:hh-serre} then gives $\HH^{2d}(\C)\ne0$.

The comparison \eqref{eq:CY-HH-comparison} transfers the cohomological bounds and the nonvanishing at both endpoints to Hochschild homology.
\end{proof}

\begin{corollary}\label{cor:cy-center}
Let $\C$ be a smooth proper weak Calabi--Yau dg category over a field of characteristic zero.
Then $\HH^0(\C)$ is a finite \'etale algebra over the field.
\end{corollary}

\begin{proof}
The algebra is finite-dimensional and commutative by \S~\ref{subsec:hochschild-invariants}.
A nilpotent element has zero trace as an endomorphism of the perfect diagonal by Theorem~\ref{thm:trace}(ii).
Lemma~\ref{lem:diagonal-injective} makes this trace injective, so the element is zero.
A finite-dimensional reduced commutative algebra over a characteristic-zero field is a product of finite separable field extensions.
\end{proof}

\section{Fractional Calabi--Yau structures}\label{sec:fractional}

To extend the results of \S~\ref{sec:cy} to fractional Calabi--Yau structures, we pass to a tensor power and take equivariant objects for a finite cyclic action.
The resulting category has a weak Calabi--Yau structure.
We use the Hochschild cohomology of this category to bound the degrees of maps from the diagonal of the original category $\C$ to powers of its Serre bimodule.
These bounds give the Hochschild support statements of Theorem~\ref{thm:fractional}.
For a pair $(r,t)$ on the lower boundary, $S_\C^r[t]$ is isomorphic to the diagonal precisely when $\Ext^t_{\C^e}(\Delta_\C,S_\C^r)$ has dimension $\dim_k\HH^0(\C)$ (Theorem~\ref{thm:serre-boundary}).
Throughout this section, $k$ is a field of characteristic zero.

\subsection{Cyclic actions and Calabi--Yau covers}

For an autoequivalence $H$ of a $k$-linear dg category $\mathcal D$, write
\[
K_H(X,Y)=\mathcal D(Y,HX)
\]
for its graph bimodule; see \cite[Theorem~4.6]{13} for the bimodule description of functors and their morphisms.
A coherent action of a group $G$ on $\mathcal D$ is a map $BG\to B\operatorname{Aut}_k(\mathcal D)$, where $\operatorname{Aut}_k(\mathcal D)$ is the space of exact $k$-linear autoequivalences of the associated stable $\infty$-category.
Write $C_m=\Z/m\Z$, with its distinguished generator.

\begin{lemma}\label{lem:cyclic-enlargement}
Let $\mathcal D$ be smooth and proper, and let $\Psi$ be an autoequivalence with $\Psi^q\simeq\id_{\mathcal D}$ for an integer $q>0$.
There is a coherent $C_{q^2}$-action on $\mathcal D$ whose generator is equivalent to $\Psi$.
\end{lemma}

\begin{proof}
The class of $\Psi$ gives a homomorphism $C_q\to\pi_0\operatorname{Aut}_k(\mathcal D)$.
The first obstruction to lifting its classifying map through the Postnikov tower lies in
\[
H^3(C_q,M),\qquad M=\HH^0(\mathcal D)^\times,
\]
with the conjugation action on $M$; see \cite[Lemmas~3.2--3.3]{BP23}.
The group $M$ is abelian because $\HH^0(\mathcal D)$ is commutative.

Write $M$ additively for the group-cohomology calculation.
If $u$ generates $C_q$ and $N_q=1+u+\cdots+u^{q-1}$, the periodic resolution with differentials $u-1,N_q,u-1,N_q,\ldots$ identifies
\[
H^3(C_q,M)=\ker N_q/(u-1)M.
\]
Under the quotient $C_{qm}\twoheadrightarrow C_q$, the norm for the larger group maps to $mN_q$.
To compare the periodic resolutions, send the free generator in degree $j$ for $C_{qm}$ to $m^{\floor{j/2}}$ times the generator for $C_q$, extending linearly along the group-ring quotient.
The differentials alternate between the generator minus one and the norm, so these maps commute with the differentials and lift the identity on $\Z$ in degree zero.
In degree three the resulting inflation map sends the class of $x$ to the class of $mx$.
For $m=q$ this class vanishes, since
\[
qx\equiv N_qx=0\pmod{(u-1)M}.
\]
Naturality of the obstruction therefore gives a lift through the second Postnikov stage for $C_{q^2}$.

For a lift through stage $j-1$, with $j\ge3$, the next obstruction lies in
\[
H^{j+1}\!\left(C_{q^2},\pi_j B\operatorname{Aut}_k(\mathcal D)\right),
\qquad
\pi_j B\operatorname{Aut}_k(\mathcal D)=\HH^{2-j}(\mathcal D).
\]
The description of the mapping space of the identity functor in \cite[Lemma~3.3]{BP23} gives these homotopy groups.
They are $k$-vector spaces with a linear action, so averaging kills their group cohomology in positive degrees.
Since $\HH^*(\mathcal D)$ is finite-dimensional in total by \S~\ref{subsec:hochschild-invariants}, only finitely many higher homotopy groups are nonzero.
Lifting through these stages gives the coherent action.
\end{proof}

For a coherent action of a finite cyclic group $G$ on $\mathcal D$, let $\Psi_h$ denote the functor associated to $h\in G$, and let $\Psi=\Psi_g$ for the chosen generator $g$.
Each $\Psi_h$ has a central equivariant structure.
Indeed, the multiplication equivalences identify $\Psi_a\Psi_h$ and $\Psi_h\Psi_a$ with the same functor $\Psi_{ah}=\Psi_{ha}$.
Shifts carry their natural $k$-linear equivariant structures.
Write $\mathcal D^G$ for the category of equivariant objects.
The forgetful functor $\operatorname{oblv}_G:\mathcal D^G\to\mathcal D$ has a left adjoint $\operatorname{Fr}_G:\mathcal D\to\mathcal D^G$, the free $G$-equivariant object functor \cite[\S~3.2 and Lemma~3.3]{Perry21}.
For $X\in\mathcal D$, there is a natural equivalence
\[
\operatorname{oblv}_G\operatorname{Fr}_G(X)\simeq\bigoplus_{a\in G}\Psi_aX.
\]
The equivariant structure on $\operatorname{Fr}_G(X)$ comes from the equivalences $\Psi_h\Psi_aX\simeq\Psi_{ha}X$, which permute the summands by $a\mapsto ha$.

\begin{lemma}\label{lem:cyclic-cy-cover}
Suppose $\mathcal D\ne0$ is smooth and proper and is equipped with a coherent action of a finite cyclic group $G$ whose generator is represented by $\Psi$.
Assume $S_{\mathcal D}\simeq K_\Psi[s]$ in the derived category of $\mathcal D$-bimodules.
Then $\mathcal D^G$ is nonzero, smooth, proper, and weakly $s$-Calabi--Yau.
\end{lemma}

\begin{proof}
Smoothness and properness follow from \cite[Proposition~3.15]{BP23}, since the order of $G$ is invertible in $k$.
If $X\ne0$, the identity summand of $\operatorname{oblv}_G \operatorname{Fr}_G(X)$ shows that $\operatorname{Fr}_G(X)\ne0$.
The description of the Serre functor is the cyclic-cover result of \cite[Lemma~6.5]{Perry21}.
We spell out why the Serre pairing restricts to a perfect pairing on equivariant morphisms, using the canonical equivariance of Serre duality as in \cite[Lemma~5.1 and Proposition~5.2]{BO23}.

Equip $K_\Psi$ with its central equivariant structure and $\Delta_{\mathcal D}^{\vee}$ with the canonical structure obtained by transport of morphisms and linear duality.
Tensor--Hom adjunction gives
\begin{equation}\label{eq:cyclic-serre-pairing}
\RHom_{\mathcal D^e}(K_\Psi[s],\Delta_{\mathcal D}^{\vee})
\simeq
\RHom_k\!\left(\HH(\mathcal D;K_\Psi)[s],k\right).
\end{equation}
Here $\HH(\mathcal D;K_\Psi)$ is the derived tensor product of $K_\Psi$ with the left diagonal.
Transport along an equivalence acts by simultaneous conjugation on the two factors of this tensor product.
The adjunction in \eqref{eq:cyclic-serre-pairing} is natural for this action, including the natural linearization of the shift.

When $h=a=g$, both multiplication maps in the central equivariant structure are the same.
Thus the isomorphism commuting $\Psi$ with itself is the identity of $\Psi^2$.
The action of $g$ on $\HH(\mathcal D;K_\Psi)$ is consequently the action of $(\Psi,\id_{\Psi^2})$ on the categorical trace of $\Psi$.
This action is homotopic to the identity by circle invariance of the trace of an automorphism \cite[Theorem~2.12, Remark~2.14, and Proposition~4.24]{HSS17}.
Consequently $g$ fixes every degree-zero class on the left of \eqref{eq:cyclic-serre-pairing}, including the chosen bimodule equivalence $K_\Psi[s]\simeq\Delta_{\mathcal D}^{\vee}$.

For a finite group in characteristic zero, the cohomology of homotopy invariants is the invariant part of cohomology.
The chosen class thus lifts to an equivariant map of bimodules.
Forgetting the action detects equivalences, so this lift is an equivalence.
For equivariant objects $X,Y$, it gives an equivariant identification
\[
\mathcal D(\operatorname{oblv}_G Y,\Psi\operatorname{oblv}_G X)[s]\simeq\mathcal D(\operatorname{oblv}_G X,\operatorname{oblv}_G Y)^\vee.
\]
As $X$ varies, its equivariant structure identifies the central lift of $\Psi$ on $\mathcal D^G$ with the identity functor.
Taking invariants in the displayed formula, we can commute invariants with linear duality by averaging and obtain
\[
\mathcal D^G(Y,X[s])\simeq\mathcal D^G(X,Y)^\vee.
\]
Since these identifications come from an equivariant bimodule equivalence, they define the weak Calabi--Yau isomorphism on $\mathcal D^G$.
\end{proof}

For $h\in G$, the central equivariant structure on $\Psi_h$ induces the conjugation action on $\Ext^n_{\mathcal D^e}(\Delta_{\mathcal D},K_{\Psi_h})$.
The invariants in each such group embed into the Hochschild cohomology of the equivariant category by \cite[Theorem~4.4]{Perry21}.
We describe the embedding explicitly to compute powers of degree-zero classes.

\begin{lemma}\label{lem:twisted-sector}
For every $h\in G$ and $n\in\Z$, there is an injective linear map
\[
\Ext^n_{\mathcal D^e}(\Delta_{\mathcal D},K_{\Psi_h})^G
\longrightarrow
\HH^n(\mathcal D^G).
\]
For $n=0$, the $\ell$th power of the image of $v:\id_{\mathcal D}\to \Psi_h$ is the image in the $h^\ell$ component of the iterated composite
\[
\id_{\mathcal D}\xrightarrow{v}\Psi_h
\xrightarrow{\Psi_hv}\Psi_h^2
\longrightarrow\cdots
\xrightarrow{\Psi_h^{\ell-1}v}\Psi_h^\ell
\simeq \Psi_{h^\ell}.
\]
For $h=1$, the injection respects products in all degrees.
\end{lemma}

\begin{proof}
Exactness of invariants identifies an invariant cohomology class with a class of equivariant transformations.
Evaluate such a transformation on an equivariant object $X$ and compose with its structure map $\Psi_h\operatorname{oblv}_G X\simeq \operatorname{oblv}_G X$, shifted by $n$.
This gives a degree-$n$ endomorphism of the identity functor on $\mathcal D^G$.

To prove injectivity, postcompose this transformation with $\operatorname{oblv}_G$ and precompose it with $\operatorname{Fr}_G$.
Using the natural equivalence $\operatorname{oblv}_G\operatorname{Fr}_G\simeq\bigoplus_{a\in G}\Psi_a$, we obtain a degree-$n$ transformation of this direct sum.
Compose with the inclusion of the identity summand in the source and the projection to the $h$ summand in the target.
The resulting matrix entry is the original map $\id_{\mathcal D}\to \Psi_h[n]$, with the unit equivalences understood.
All these operations are induced by maps of quasi-functor bimodules, so the matrix entry recovers the original Ext class.

For a degree-zero class, compose the resulting endomorphism on equivariant objects $\ell$ times.
Naturality lets us move the transformations past the structure maps, and the multiplication equivalences combine those maps into the structure map for $h^\ell$.
We obtain the iterated composite in the statement followed by this structure map.
In the identity component, taking the induced endomorphism on equivariant objects respects composition in every degree.
\end{proof}

\subsection{Fractional Calabi--Yau dimension}

Fix a nonzero smooth proper category $\C$ and a fractional Serre relation \eqref{eq:fractional-serre}.
To construct a category with a weak Calabi--Yau structure, set
\begin{equation}\label{eq:fractional-cover-data}
\mathcal D=\C^{\otimes q},
\qquad
\Psi=S_{\mathcal D}[-p],
\qquad
N=q^2.
\end{equation}
The category $\mathcal D$ is smooth and proper because these properties pass to tensor products.
It is nonzero because the external power of a nonzero identity class is nonzero.
The dual of its diagonal is the external product of the dual diagonals of the factors, so $S_{\mathcal D}=S_\C^{\boxtimes q}$ and
\[
\Psi^q\simeq(S_\C^q)^{\boxtimes q}[-pq]\simeq\id_{\mathcal D}.
\]
Choose a coherent $G=C_N$-action with generator $\Psi$ by Lemma~\ref{lem:cyclic-enlargement}, and give $\mathcal D^{\otimes N}$ the diagonal action.
Set
\begin{equation}\label{eq:fractional-cover}
\mathcal E=(\mathcal D^{\otimes N})^G.
\end{equation}
The generator on $\mathcal D^{\otimes N}$ is $\Psi^{\boxtimes N}$, and
\[
S_{\mathcal D^{\otimes N}}\simeq \Psi^{\boxtimes N}[Np].
\]
It follows from Lemma~\ref{lem:cyclic-cy-cover} that $\mathcal E$ is nonzero, smooth, proper, and weakly $Np$-Calabi--Yau.
The same construction applies after extending the ground field.

\begin{theorem}[Support for powers of the Serre kernel]\label{thm:serre-support}
Let $\C\ne0$ be a smooth proper $k$-linear dg category with $S_\C^q\simeq\Delta_\C[p]$ for $q>0$.
Then $p\ge0$, and for every $r,t\in\Z$,
\[
\Ext^t_{\C^e}(\Delta_\C,S_\C^r)=0
\qquad\text{unless}\qquad
0\le qt+rp\le2p.
\]
\end{theorem}

\begin{proof}
Theorem~\ref{thm:dimension}\ref{itm:cy-charzero-dimension} applied to $\mathcal E$ gives $Np\ge0$, hence $p\ge0$.
By the scalar-extension statements of \S~\ref{subsec:hochschild-invariants}, we may prove the support assertion over an algebraic closure and use \eqref{eq:fractional-cover-data}--\eqref{eq:fractional-cover} there.

Suppose
\[
0\ne\alpha:\Delta_\C\longrightarrow S_\C^r[t].
\]
Its $q$th external power is nonzero by the K\"unneth isomorphism \eqref{eq:external-hom}.
Since
\[
(S_\C^r[t])^{\boxtimes q}
\simeq S_{\mathcal D}^r[qt]
\simeq K_{\Psi^r}[qt+rp],
\]
this external power belongs to $\Ext^{qt+rp}_{\mathcal D^e}(\Delta_{\mathcal D},K_{\Psi^r})$.
The coherent multiplication maps identify $\Psi^r$ with the action functor for $g^r$, whose central equivariant structure makes this Ext group a $G$-representation.
Over the algebraic closure, we can choose a nonzero eigenvector $w$ for the generator.
Its eigenvalue $\lambda$ satisfies $\lambda^N=1$.

Consider the external power $w^{\boxtimes N}$, formed by tensoring the map to the shifted kernel $K_{\Psi^r}[qt+rp]$ and collecting the shifts.
It is nonzero by K\"unneth, including in odd degree, since the copies of the map lie in distinct tensor factors.
The diagonal $G$-action preserves the order of those factors, and its structure maps have degree zero.
Thus the generator acts on the external power by $\lambda^N$, so this power is invariant.
Its target kernel represents the $g^r$ component on $\mathcal D^{\otimes N}$ with shift $N(qt+rp)$.
By Lemma~\ref{lem:twisted-sector} the class has nonzero image in
\[
\HH^{N(qt+rp)}(\mathcal E).
\]
Applying Theorem~\ref{thm:dimension}\ref{itm:cy-charzero-support} to the weak $Np$-Calabi--Yau category $\mathcal E$ yields
\[
0\le N(qt+rp)\le2Np.
\]
Dividing by $N$ proves the assertion over the algebraic closure, and faithful scalar extension gives the assertion over $k$.
\end{proof}

\begin{lemma}\label{lem:fractional-center}
Under the hypotheses of Theorem~\ref{thm:serre-support}, the algebra $\HH^0(\C)$ is finite \'etale over $k$.
\end{lemma}

\begin{proof}
This algebra is finite-dimensional and commutative, so it suffices to prove that it is reduced over an algebraic closure.
We work over that closure for the rest of the proof.
Suppose that $0\ne u\in\HH^0(\C)$ is nilpotent.
Its external $q$th power is a nonzero nilpotent in $\HH^0(\mathcal D)$.
The nilradical of $\HH^0(\mathcal D)$ is a nonzero $G$-stable subspace, so it contains a nonzero eigenvector $w$.
Then $w^{\boxtimes N}$ is a nonzero invariant nilpotent in $\HH^0(\mathcal D^{\otimes N})$.
The injection for the identity component in Lemma~\ref{lem:twisted-sector} preserves products.
It would therefore give a nonzero nilpotent in $\HH^0(\mathcal E)$, contrary to Corollary~\ref{cor:cy-center} for the weak Calabi--Yau category $\mathcal E$.
\end{proof}

\begin{proof}[Proof of Theorem~\ref{thm:fractional}, assuming Theorem~\ref{thm:trace}]
Theorem~\ref{thm:serre-support} with $r=0$ gives
\[
\HH^t(\C)=0\qquad\text{for }t\notin[0,2p/q].
\]
With $r=1$, the identification \eqref{eq:serre-hochschild} gives
\[
\HH_i(\C)=0\qquad\text{for }i\notin[-p/q,p/q].
\]
The same theorem proves $p\ge0$, and Lemma~\ref{lem:fractional-center} proves finite \'etaleness of $\HH^0(\C)$.

Suppose now that $p=0$.
Apply Lemmas~\ref{lem:cyclic-enlargement} and~\ref{lem:cyclic-cy-cover} to $\C$ with $\Psi=S_\C$.
For the resulting action of $G=C_{q^2}$, write $\operatorname{Fr}_G:\C\to\C^G$ for the free $G$-equivariant object functor.
Since $\C^G$ is weakly $0$-Calabi--Yau, Theorem~\ref{thm:dimension}\ref{itm:cy-charzero-dimension} identifies it up to Morita equivalence with a finite-dimensional separable semisimple algebra.
A perfect complex over such an algebra splits into shifts of simple modules.
Hence the degree-zero endomorphism algebra of each object of the invariant category is semisimple.

For $X\in\C$, let $T=\End_{H^0(\C^G)}(\operatorname{Fr}_G X)$.
The adjunction $\operatorname{Fr}_G\dashv\operatorname{oblv}_G$ gives a finite group grading
\[
T=\bigoplus_{h\in G}\Hom_{H^0(\C)}(X,\Psi_hX),
\qquad
T_1=\End_{H^0(\C)}(X).
\]
Multiplication is composition after applying the relevant action functor and identifying the target by the multiplication equivalence.
The regular trace pairing
\[
T\otimes_k T\longrightarrow k,
\qquad
(a,b)\longmapsto\operatorname{tr}_k(L_{ab}\mid T)
\]
is perfect by the calculation for a semisimple algebra in the proof of Theorem~\ref{thm:dimension}\ref{itm:cy-charzero-dimension}.
Here $L_c$ denotes left multiplication by $c$.
For $h\ne1$, left multiplication by a homogeneous element of degree $h$ has zero diagonal blocks with respect to the grading.
Thus $T_1$ is orthogonal to every $T_h$ with $h\ne1$, and the restriction of the pairing to $T_1$ is perfect.
If $a$ lies in the radical of $T_1$, then $ab$ is nilpotent for every $b\in T_1$, so $L_{ab}$ has trace zero on $T$.
Nondegeneracy forces $a=0$.

Thus $\End_{H^0(\C)}(X)$ is semisimple for every $X$.
Lemma~\ref{lem:semisimple-endomorphisms} shows that $\C$ is Morita equivalent to a finite-dimensional separable semisimple algebra.
Conversely, such an algebra has a weak $0$-Calabi--Yau structure by Theorem~\ref{thm:dimension}\ref{itm:cy-charzero-dimension}, so its Serre kernel is the diagonal.
The fractional relation then forces $p=0$, since a nonzero object in a proper category cannot be isomorphic to a nontrivial shift of itself.
In particular a Serre functor of finite order is isomorphic to the identity.
\end{proof}

The relation $S_\C^q\simeq\Delta_\C[p]$ also computes both Serre dimensions of Elagin--Lunts.
Choose a split generator $P$ by Lemma~\ref{lem:generator}, and write $n=qm+j$ with $0\le j<q$.
The cohomological support of $\Ext^*_\C(P,S_\C^nP)$ is the support of $\Ext^*_\C(P,S_\C^jP)$ translated by $-mp$.
For each of the finitely many values of $j$, properness makes the latter support finite.
It is nonempty because $P$ generates and $S_\C^jP\ne0$.
Negating each endpoint of the translated support and dividing by $n$ therefore gives a limit of $p/q$ as $n\to\infty$.
By the definitions in \cite[\S~5]{6}, the lower and upper Serre dimensions both equal $p/q$.

\subsection{Serre periods}

On the lower boundary of Theorem~\ref{thm:serre-support}, the dimension of the Ext group counts the geometric components on which the shifted Serre power is the identity.

\begin{theorem}[Detection of Serre periods]\label{thm:serre-boundary}
Let $\C\ne0$ be smooth and proper with $S_\C^q\simeq\Delta_\C[p]$, where $q>0$.
Suppose $r,t\in\Z$ satisfy $qt+rp=0$.
If $\HH^0(\C)=k$, then
\[
\Ext^t_{\C^e}(\Delta_\C,S_\C^r)\ne0
\quad\Longleftrightarrow\quad
S_\C^r[t]\simeq\Delta_\C.
\]
When this group is nonzero, it is one-dimensional and every nonzero map $\Delta_\C\to S_\C^r[t]$ is an equivalence.
For arbitrary $\HH^0(\C)$,
\[
\dim_k\Ext^t_{\C^e}(\Delta_\C,S_\C^r)
\le
\dim_k\HH^0(\C),
\]
with equality if and only if $S_\C^r[t]\simeq\Delta_\C$.
This dimension is the number of summands of $\C_{\bar k}$, defined by the primitive idempotents of $\HH^0(\C_{\bar k})$, on which $S_\C^r[t]$ is the identity.
\end{theorem}

\begin{proof}
Assume first that $k$ is algebraically closed and $\HH^0(\C)=k$.
Let $\alpha:\Delta_\C\to S_\C^r[t]$ be nonzero.
Use the construction \eqref{eq:fractional-cover-data}--\eqref{eq:fractional-cover} and choose the eigenvector $w$ as in the proof of Theorem~\ref{thm:serre-support}.
The equality $qt+rp=0$ makes
\[
v=w^{\boxtimes N}:\id_{\mathcal D^{\otimes N}}\longrightarrow H
\]
a degree-zero invariant transformation, where $H$ is the action functor corresponding to $g^r$ on $\mathcal D^{\otimes N}$.
Its image $z\in\HH^0(\mathcal E)$ is nonzero by Lemma~\ref{lem:twisted-sector}.
Corollary~\ref{cor:cy-center} makes $\HH^0(\mathcal E)$ reduced, so $z^N\ne0$.
The power formula in Lemma~\ref{lem:twisted-sector} shows that the composite
\begin{equation}\label{eq:boundary-composite}
\id\xrightarrow{v}H\xrightarrow{Hv}H^2
\longrightarrow\cdots\longrightarrow H^N\simeq\id
\end{equation}
is a nonzero element of $\HH^0(\mathcal D^{\otimes N})$.
The equivalence $H^N\simeq\id$ here comes from the coherent action.

The support bound gives $\HH^{<0}(\C)=0$, so only degree-zero classes can contribute to degree zero in the K\"unneth formula.
Since $\HH^0(\C)=k$, we find
\[
\HH^0(\mathcal D^{\otimes N})
=\HH^0(\C^{\otimes qN})
=k.
\]
It follows that \eqref{eq:boundary-composite} is multiplication by a nonzero scalar and hence is invertible.
Its first arrow is therefore a split monomorphism.
Applying powers of $H$ shows that each successive arrow is also a split monomorphism.
The last arrow is a split epimorphism as well, since the full composite is invertible.
Cancelling this isomorphism and repeating the argument backwards shows that $v$ is an isomorphism.

We have obtained an isomorphism of kernels
\[
\Delta_{\C^{\otimes qN}}\simeq(S_\C^r[t])^{\boxtimes qN}.
\]
The source has degree-zero endomorphism algebra $k$, so the space of degree-zero maps between these isomorphic kernels is one-dimensional.
By K\"unneth, $\alpha^{\boxtimes qN}$ is a nonzero member of this space and is therefore an isomorphism.
Evaluate it at the external powers of any pair of objects $(X,Y)$.
On total cohomology the resulting map is the $qN$th tensor power of the map induced by $\alpha_{X,Y}$.
For a map $f:V\to W$ of finite-dimensional graded vector spaces, invertibility of $f^{\otimes qN}$ gives
\[
(\operatorname{rank}f)^{qN}=(\dim_kV)^{qN}=(\dim_kW)^{qN}.
\]
As $qN>0$, the rank of $f$ equals the dimension of its source and target, even if both are zero.
Properness gives the requisite finite dimensionality at each pair $(X,Y)$, so $\alpha$ is an equivalence of bimodules.

For a general field with $\HH^0(\C)=k$, scalar extension gives $\HH^0(\C_{\bar k})=\bar k$ and preserves the nonvanishing of $\alpha$.
Over the algebraic closure this map is an equivalence by the preceding argument.
Its cone therefore vanishes after faithful extension of scalars, so $\alpha$ is already an equivalence over $k$.
Conversely, an equivalence $\Delta_\C\simeq S_\C^r[t]$ gives a nonzero class and identifies the Ext group with $\HH^0(\C)=k$.

For an arbitrary degree-zero center, put $R=\HH^0(\C)$.
By Lemma~\ref{lem:fractional-center}, $R$ is finite \'etale.
After extension to $\bar k$ its primitive idempotents decompose $\C_{\bar k}$ into $\dim_kR$ nonzero orthogonal components, each with degree-zero Hochschild cohomology $\bar k$, by Lemma~\ref{lem:central-decomposition}.
The Serre functor preserves each component.
By the case already proved, a component contributes one dimension to the lower-boundary Ext group if the shifted Serre power is the identity there, and zero otherwise.
This gives both the dimension formula and the bound.

This Ext group is an $R$-module by precomposition.
If equality holds in the dimension bound, it has rank one over every field factor of $R$ and is therefore a free rank-one $R$-module.
Choose an $R$-generator $\alpha$.
After extension to $\bar k$, its restriction to every component is nonzero and hence is an equivalence by the connected case.
Faithful scalar extension again shows that $\alpha$ is an equivalence over $k$.
Conversely, an equivalence identifies the Ext group with $R$ and gives equality.
\end{proof}

Every relation $S_\C^r[t]\simeq\Delta_\C$ lies on the lower boundary.
Indeed, its $q$th power identifies the shift $[rp+qt]$ with the identity, and properness excludes a nontrivial shift period for a nonzero category.
Thus Theorem~\ref{thm:serre-boundary} detects all such relations.
The pair $(r,t)$ with least $r>0$ giving equality in the dimension bound is the Serre period, even when the exponent $q$ in the chosen relation is not minimal.

Under the bimodule Serre duality \eqref{eq:kernel-serre-duality}, the pair $(r,t)$ is sent to $(2-r,-t)$.
The corresponding quantity is $2p-(qt+rp)$, so this duality exchanges the two boundaries.
In particular, if $\HH^0(\C)=k$ and $qt+rp=2p$, the Ext group is nonzero precisely when $S_\C^{2-r}[-t]\simeq\Delta_\C$, and it is then a line.
For arbitrary center, its dimension is at most $\dim_k\HH^0(\C)$, with equality precisely for that reflected relation.

\begin{corollary}[Recognition of an integral Calabi--Yau structure]\label{cor:cy-recognition}
Let $\C\ne0$ be smooth and proper with a fractional Calabi--Yau structure of integral dimension $d$.
Then
\[
\dim_k\HH_{-d}(\C)\le\dim_k\HH^0(\C),
\]
and equality holds if and only if $\C$ admits a weak $d$-Calabi--Yau structure.
If $\HH^0(\C)=k$, this is equivalent to $\HH_{-d}(\C)\ne0$.
\end{corollary}

\begin{proof}
Choose $S_\C^q\simeq\Delta_\C[p]$ with $p=qd$.
At the lower-boundary pair $(r,t)=(1,-d)$, Theorem~\ref{thm:serre-boundary} bounds the dimension of the group
\[
\Ext^{-d}_{\C^e}(\Delta_\C,S_\C)\simeq\HH_{-d}(\C)^\vee
\]
where we have used \eqref{eq:serre-hochschild} to identify the two sides.
Equality in the bound holds exactly when $S_\C[-d]\simeq\Delta_\C$, the condition for a weak $d$-Calabi--Yau structure.
\end{proof}

\begin{remark}[Torsion canonical bundles]\label{rem:torsion-canonical}
Let $X$ be smooth, geometrically connected, and projective of dimension $d$, with canonical bundle of order $\ell$.
Its Serre functor is tensor product with $\omega_X$ followed by $[d]$, so its Serre kernel satisfies $S_{\Perf(X)}^\ell\simeq\Delta_{\Perf(X)}[\ell d]$.
For every $r\in\Z$, the two kernels on the lower boundary are sheaves on the diagonal, giving
\[
\Ext^{-rd}_{\Perf(X)^e}
   \bigl(\Delta_{\Perf(X)},S_{\Perf(X)}^r\bigr)
\simeq H^0(X,\omega_X^r).
\]
A nonzero section of the torsion line bundle $\omega_X^r$ has a nonzero tensor power in $H^0(X,\mathcal O_X)=k$.
It is consequently nowhere zero and trivializes $\omega_X^r$.
Thus these lower-boundary spaces are lines exactly when $\ell$ divides $r$.

For a complex Enriques surface, $\omega_X$ has order two, so the fractional dimension is two and the least positive $q$ for which $S^q$ is a shift is two \cite[Example~6.7]{Perry21}.
The lower-boundary Ext group therefore vanishes for every odd power of the Serre kernel.
In particular $\HH_{-2}(X)=0$, although $S_{\Perf(X)}^2\simeq\Delta_{\Perf(X)}[4]$.
Thus the fractional dimension is integral, but the category has no weak Calabi--Yau structure of that dimension.
\end{remark}

\subsection{Small fractional dimension}

The Hochschild support bounds also control first-order deformations.
A marked first-order Morita deformation of $\C$ is a $k[\epsilon]/(\epsilon^2)$-linear dg category together with a Morita equivalence from its derived special fiber to $\C$, as in \cite[Definition~3.2]{KellerLowen09}.
Equivalences of such deformations are required to respect this marking.

\begin{corollary}\label{cor:small-fractional}
Let $\C\ne0$ be smooth and proper with fractional Calabi--Yau dimension $\delta$.
If $\delta<1$, then
\[
\HH^j(\C)=0\quad(j\ge2),
\qquad
\HH_i(\C)=0\quad(i\ne0),
\]
and every marked first-order Morita deformation of $\C$ is equivalent to the constant deformation.
If $\delta<\tfrac12$, then $\HH^j(\C)=0$ for every $j>0$.
\end{corollary}

\begin{proof}
The vanishings follow from the two Hochschild support intervals in Theorem~\ref{thm:fractional}.
Keller--Lowen construct a canonical map from equivalence classes of marked first-order Morita deformations to $\HH^2(\C)$, and this map is injective when the morphism complexes have bounded-above cohomology \cite[Propositions~3.3 and~3.7]{KellerLowen09}.
Properness makes the morphism cohomology bounded above for each pair of objects, as required by \cite[Definition~3.4]{KellerLowen09}.
When $\HH^2(\C)=0$, injectivity implies that every marked deformation represents the class of the constant one.
\end{proof}

\begin{remark}\label{rem:dynkin-a2}
Let $A$ be the complex path algebra of the quiver $1\to2$.
The category $\Perf(A)$ is smooth and proper, and its Serre kernel is $A^\vee$.
The Dynkin periodicity relation is an isomorphism of bimodules
\[
(A^\vee)^{\otimes_A3}\simeq A[1],
\]
as follows from the bimodule calculation in the proof of \cite[Theorem~8.4]{Keller13}.
Thus $\Perf(A)$ has fractional Calabi--Yau dimension $1/3$.
By Corollary~\ref{cor:small-fractional}, its positive Hochschild cohomology vanishes and its marked first-order Morita deformations are trivial.
If it were Morita equivalent to a semisimple algebra, its Serre functor would be the identity and the displayed relation would give the impossible shift period $[1]\simeq\id$.
Thus the semisimplicity conclusion in Theorem~\ref{thm:fractional} for a Serre functor of finite order already fails in fractional dimension $1/3$.
\end{remark}

\section{Source algebras and Hochschild weight bounds}\label{sec:sources}

For each of the two kinds of endomorphism in Theorem~\ref{thm:trace}, we construct a dg algebra whose action represents the endomorphism.
Over any field, the Hochschild homology of each algebra has a lower degree bound that grows with the weight.
In characteristic $p$, the cyclotomic Frobenius takes the topological Hochschild trace of the weight-one generator to the Tate construction of the weight-$p$ summand without changing its homotopy degree (Proposition~\ref{lem:frobenius-weight}).
When the lower bound in weight $p$ exceeds the upper Hochschild bound for the target, equivariant orthogonality makes the map on relative Hochschild complexes null, and hence also its Tate construction (Lemma~\ref{lem:degree-separation}).

\subsection{Representing endomorphisms}

In this section, $\Bbbk$ denotes an arbitrary field and $\mathcal D$ a $\Bbbk$-linear dg category, understood up to its idempotent-complete pretriangulated envelope.
An action of a dg $\Bbbk$-algebra $S$ on an object $X\in\mathcal D$ is a dg-algebra map $S\to\End_{\mathcal D}(X)$.
We also allow a derived action, namely a morphism $S\to\End_{\mathcal D}(X)$ in the localization of dg algebras at quasi-isomorphisms.
Either type of action defines an exact functor
\begin{equation}\label{eq:source-functor}
F\colon\Perf(S)\longrightarrow\mathcal D,
\qquad F(S)=X.
\end{equation}
Indeed, tensoring with the bimodule defined by the action sends the free $S$-module to $X$.
Since tensoring preserves shifts, finite direct sums, mapping cones, and direct summands, it takes every perfect $S$-module to a perfect object of $\mathcal D$.
If a homogeneous closed element $x\in S$ maps to the endomorphism class $f$ in cohomology, Morita invariance and naturality of the Hochschild trace give
\begin{equation}\label{eq:source-trace}
\HH(F)([x])=\tau_X(f).
\end{equation}
Here $[x]$ denotes the class of $x$ as a length-zero Hochschild chain.

For the two finite-cell sources constructed next, when $\mathcal D$ is smooth and proper we can realize the actions by strict dg functors.
By Lemma~\ref{lem:generator}, we may choose a smooth proper dg algebra $A$ presenting $\mathcal D$.
Represent $X$ by a homotopically projective perfect $A$-module $P$ and choose the representatives and nullhomotopies below in $\End_A(P)$.
Each action then gives a dg functor from the one-object dg category $S$ to the full dg subcategory on the two $A$-modules $A$ and $P$.
This subcategory is Morita equivalent to $\mathcal D$.

For $f\in\Ext^{-m}_{\mathcal D}(X,X)$ with $m>0$, choose a closed representative.
Sending $x$ to that representative defines an action of the free associative dg algebra
\begin{equation}\label{eq:negative-source}
S=T_{\Bbbk}(\Bbbk x)=\Bbbk\langle x\rangle,
\qquad |x|=-m,\quad dx=0,\quad\wt(x)=1.
\end{equation}

For a nilpotent class $f\in\End_{H^0(\mathcal D)}(X)$, choose $n\ge2$ with $f^n=0$.
For a closed representative, again denoted $f$, the equation $f^n=0$ in cohomology means that $dh_X=f^n$ for some $h_X$ of degree $-1$.
These choices define an action of
\begin{equation}\label{eq:nilpotent-source}
\begin{gathered}
S_n=\Bbbk\langle x,h\rangle,
\qquad |x|=0,\quad |h|=-1,\quad dx=0,\quad dh=x^n,\\
\wt(x)=1,\qquad\wt(h)=n,
\end{gathered}
\end{equation}
by $x\mapsto f$ and $h\mapsto h_X$.
Thus an action of $S_n$ amounts to a closed endomorphism together with a choice of nullhomotopy of its $n$th power.

Both sources are finite-cell dg algebras.
In each case we adjoin finitely many free generators in succession, with the differential of each generator in the algebra on the preceding ones.

\subsection{Degree bounds in fixed weight}

A nonnegative weight grading on a dg $\Bbbk$-algebra $S$ is a decomposition $S=\bigoplus_{w\ge0}S_{(w)}$ into subcomplexes, with multiplication adding weights and the unit in weight zero.
Weight gives a grading in addition to homological degree.
Both source algebras carry such a grading, with $S_{(0)}=\Bbbk$.

In simplicial degree $s$, the cyclic bar construction has term $S^{\otimes_{\Bbbk}(s+1)}$.
The weight of a homogeneous tensor is the sum of the weights of its factors.
Multiplication, insertion of the unit, and cyclic permutation preserve total weight, as does the internal differential.
The resulting Hochschild complex therefore splits as
\[
\HH(S/\Bbbk)\simeq\bigoplus_{w\ge0}\HH(S/\Bbbk)_{(w)},
\]
where $\HH(S/\Bbbk)_{(w)}$ denotes the weight-$w$ Hochschild complex.
The Connes operator also preserves weight (see \cite[\S\S~5.3.2--5.3.3]{19} for the dg Hochschild and cyclic constructions).
Since the splitting is defined on the cyclic bar object, each summand inherits a circle action on realization \cite[Proposition~B.5]{10}.

We use homological degrees in the calculation below.
Thus $x$ has degree $m$ in \eqref{eq:negative-source}, and $x$ and $h$ have degrees $0$ and $1$ in \eqref{eq:nilpotent-source}.
Normalized chains of bar length $s$ have underlying tensor complex $S\otimes_{\Bbbk}(S/(\Bbbk\cdot1))^{\otimes_{\Bbbk}s}$ \cite[\S~5.3.2]{19}.
A tensor of internal homological degree $a$ has total homological degree $a+s$.

\begin{proposition}\label{prop:weight-bound}
Over every field $\Bbbk$ and for every integer $w>0$:
\begin{enumerate}
\item if $S=\Bbbk\langle x\rangle$ with $|x|_{\mathrm{hom}}=m>0$, then $\HH(S/\Bbbk)_{(w)}$ is $wm$-connective;
\item for $S_n$ in \eqref{eq:nilpotent-source}, $\HH(S_n/\Bbbk)_{(w)}$ is $\ceil{(w-n+1)/(2n-1)}$-connective.
\end{enumerate}
\end{proposition}

\begin{proof}
For the free algebra, a normalized Hochschild tensor of weight $w$ has internal degree $wm$.
If its bar length is $s$, its total degree is $wm+s\ge wm$, as required for~(i).

For~(ii), we first bound the homology of $S_n$ in each weight.
Put $(S_n)_{(w)}=0$ for $w<0$.
For $0\le w<n$, the weight-$w$ complex is $\Bbbk x^w$ in degree zero.
For $w\ge n$, sorting words by their first letter gives
\[
(S_n)_{(w)}=x(S_n)_{(w-1)}\oplus h(S_n)_{(w-n)},
\qquad d(hb)=x^n b-h\,db.
\]
After identifying the first summand with $(S_n)_{(w-1)}$, this complex is the cone of the injective chain map
\[
x^{n-1}\colon(S_n)_{(w-n)}\longrightarrow(S_n)_{(w-1)}.
\]
The cone is thus quasi-isomorphic to the cokernel in $(S_n)_{(w-1)}$.
The quotient kills precisely the span of words beginning with $x^{n-1}$.
Every remaining word begins with $x^jh$ for a unique $0\le j\le n-2$, and the suffix following this $h$ has weight $w-n-j-1$.
Thus the cokernel is
\[
\bigoplus_{j=0}^{n-2}x^j h(S_n)_{(w-n-j-1)}.
\]
The term of the differential that replaces the first $h$ by $x^n$ vanishes in the quotient, leaving $-x^j h\,d$ on each summand.
Passing to homology gives
\begin{equation}\label{eq:word-recurrence}
H_i((S_n)_{(w)})\simeq
\bigoplus_{j=0}^{n-2}H_{i-1}((S_n)_{(w-n-j-1)}).
\end{equation}
Induction on $w$, starting with $0\le w<n$, now gives
\begin{equation}\label{eq:word-bound}
H_i((S_n)_{(w)})\ne0
\quad\Longrightarrow\quad
w\le(2n-1)i+n-1.
\end{equation}
Indeed, passing from a nonzero summand on the right of \eqref{eq:word-recurrence} to the left increases degree by one and weight by $n+j+1\le2n-1$.

Now filter the normalized Hochschild complex by bar length.
On taking internal homology, the K\"unneth formula over $\Bbbk$ identifies each term of bar length $s$ with a tensor product of $s+1$ homology groups.
The weight estimate applies to the reduced factors as well, since reduction removes only the weight-zero unit.
For a nonzero homogeneous tensor of internal degree $a$, summing \eqref{eq:word-bound} over the factors gives
\[
w\le(2n-1)a+(n-1)(s+1)
\le(2n-1)(a+s)+n-1.
\]
At fixed weight $w$, the spectral sequence is finite.
Each reduced factor has positive weight, so $s\le w$, and the internal degree is at most $\floor{w/n}$.
Since $a+s$ is the total homological degree, the displayed inequality proves~(ii).
\end{proof}

For the free algebra, the lower bound grows with the weight because $x$ has positive homological degree.
For $S_n$, the same growth follows from the relation $dh=x^n$ and the recurrence \eqref{eq:word-recurrence}.
The positive-characteristic argument uses only this growth, the weight-one generator, and the action functor~\eqref{eq:source-functor}.

\subsection{Endomorphisms of lowest degree}

An endomorphism in the lowest negative degree admits a square-zero source with a stronger weight bound.
The lemma also treats square-zero classes in degree zero when negative self-Ext groups vanish.
We use this source for endomorphisms of the diagonal in the Calabi--Yau application.

\begin{lemma}\label{lem:lowest-square-zero}
Let $m\ge0$, let $X\in\mathcal D$, and suppose that
$\Ext^i_{\mathcal D}(X,X)=0$ for $i<-m$.
For $f\in\Ext^{-m}_{\mathcal D}(X,X)$, assume also that $f^2=0$ if $m=0$.
Give the square-zero dg algebra
\[
S=\Bbbk\oplus\Bbbk x,
\qquad |x|=-m,\quad dx=0,\quad x^2=0,
\qquad \wt(x)=1,
\]
its grading with $\Bbbk$ in weight zero.
There is an exact $\Bbbk$-linear functor $\Perf(S)\to\mathcal D$ taking $S$ to $X$ and the class of $x$ to $f$.
\end{lemma}

\begin{proof}
Choose a dg model $E=\End_{\mathcal D}(X)$ and let $E_{\le0}$ be its multiplicative smart truncation, with $E^i$ in degrees $i<0$ and $Z^0(E)$ in degree zero.
Let $I\subset E_{\le0}$ consist of all terms in degrees below $-m$, the boundaries $d(E^{-m-1})$ in degree $-m$, and zero in higher degrees.
This is a differential ideal.
Indeed, multiplying a boundary in degree $-m$ by a degree-zero cycle gives a boundary, and multiplying it by an element of negative degree gives an element in a degree below $-m$.
All other products with $I$ remain below $-m$.
The lower Ext vanishing makes $I$ acyclic, so the projection to $Q=E_{\le0}/I$ is a quasi-isomorphism.

Choose a cycle in $Q^{-m}$ representing $f$.
If $m>0$, its square vanishes because $Q$ has no terms below degree $-m$.
If $m=0$, then $Q=H^0(E)$ and the square vanishes by hypothesis.
Thus sending $x$ to this cycle defines the first map in the diagram
\[
S\longrightarrow Q\xleftarrow{\ \sim\ }E_{\le0}\longrightarrow E.
\]
Inverting the quasi-isomorphism gives a derived algebra map $S\to E$.
The corresponding action on $X$ defines the required functor by tensoring as in \eqref{eq:source-functor}.
\end{proof}

\begin{lemma}\label{lem:square-zero-weight}
For the square-zero algebra in Lemma~\ref{lem:lowest-square-zero} and every $w\ge1$, the complex $\HH(S/\Bbbk)_{(w)}$ is $w(m+1)-1$-connective.
\end{lemma}

\begin{proof}
A normalized Hochschild tensor of weight $w$ contains exactly $w$ copies of $x$ and has internal homological degree $wm$.
In bar length $s$, there are $s+1$ tensor factors, so such a tensor can occur only when $s\ge w-1$.
Its total homological degree is therefore
\[
wm+s\ge wm+w-1.
\]
The entire weight-$w$ complex is concentrated in these degrees, which proves the claim.
\end{proof}

\section{Trace vanishing in positive characteristic}\label{sec:positive-characteristic}

Fix a perfect field $\kappa$ of characteristic $p>0$.
We prove two criteria for Frobenius to kill a topological Hochschild trace in a smooth proper $\kappa$-linear category.
The first uses a lower bound on relative Hochschild homology in weight $p$ and equivariant orthogonality.
The second uses growth across all positive weights, cyclotomic boundedness, and an upper bound on the Frobenius fiber.
Under Hodge-to-de Rham degeneration these criteria imply trace vanishing, from which we deduce the positive-characteristic Calabi--Yau theorem.
We write $\C_\kappa$ for a dg category over $\kappa$; in \S~\ref{sec:reduction} it will arise by specialization.

\subsection{Topological Hochschild homology}

We regard $\C_\kappa$ as a category enriched in $H\kappa$-module spectra.
Realizing its cyclic bar construction with tensor products over the sphere spectrum $\Sph$ gives its topological Hochschild homology, equipped with a circle action \cite[Definition~III.2.3]{10}, \cite[Construction~2.3]{9}.
For a spectrum $Z$ with an action of the cyclic group $C_p$ of order $p$, its homotopy orbits and homotopy fixed points are the colimit and limit of its action diagram over $BC_p$.
The norm map defines the Tate construction by the cofiber sequence
\begin{equation}\label{eq:norm}
Z_{hC_p}\longrightarrow Z^{hC_p}\longrightarrow Z^{tC_p}.
\end{equation}
The Tate construction is exact and lax symmetric monoidal \cite[Definition~I.1.13 and Theorem~I.3.1]{10}.
The cyclotomic Frobenius of Nikolaus and Scholze is a natural map \cite[\S~III.2]{10}, \cite[Construction~2.5]{9}
\begin{equation}\label{eq:frobenius}
\varphi_{\C_\kappa}\colon\THH(\C_\kappa)\longrightarrow\THH(\C_\kappa)^{tC_p}.
\end{equation}
Here $C_p$ acts by restriction of the circle action, and the Frobenius is circle-equivariant when the residual action on the target is transported along $S^1/C_p\simeq S^1$, $[z]\mapsto z^p$.

We give $H\kappa$ the trivial circle action.
Extension of scalars along the canonical augmentation $\THH(\kappa)\to H\kappa$ induces a circle-equivariant equivalence
\begin{equation}\label{eq:relative-hh}
\THH(\C_\kappa)\otimes_{\THH(\kappa)}H\kappa\simeq\HH(\C_\kappa/\kappa)
\end{equation}
and hence a natural map $c_{\C_\kappa}\colon\THH(\C_\kappa)\to\HH(\C_\kappa/\kappa)$.
Here \eqref{eq:relative-hh} identifies the extension of scalars with the usual relative Hochschild complex and its circle action \cite[Construction~2.6 and Remark~2.7]{9}.

For $X_\kappa\in\C_\kappa$, include the summand $\C_\kappa(X_\kappa,X_\kappa)$ in simplicial degree zero of the cyclic bar construction and then pass to the realization $\THH(\C_\kappa)$.
For every $m\in\Z$, we have $\pi_m\C_\kappa(X_\kappa,X_\kappa)=\Ext^{-m}_{\C_\kappa}(X_\kappa,X_\kappa)$, and the induced map on $\pi_m$ is the topological Hochschild trace
\begin{equation}\label{eq:top-trace}
\tau_{X_\kappa}^{\toptr}\colon
\Ext^{-m}_{\C_\kappa}(X_\kappa,X_\kappa)
\longrightarrow\pi_m\THH(\C_\kappa).
\end{equation}
For a dg $\kappa$-algebra $S$, Morita invariance identifies $\THH(S)$ with $\THH(\Perf(S))$.
We write $\tau_S^{\toptr}(x)$ for the trace of a closed element $x$ acting on the free $S$-module.
It is the image of the class of $x$ under the length-zero map $S\to\THH(S)$.
These length-zero trace maps are natural for $\kappa$-linear exact functors.
In particular, the action functor~\eqref{eq:source-functor} over $\kappa$ takes $\tau_S^{\toptr}(x)$ to $\tau_{X_\kappa}^{\toptr}(f_\kappa)$.
Under \eqref{eq:relative-hh}, the map $c_{\C_\kappa}$ is induced by the comparison from the cyclic bar construction over $\Sph$ to that over $H\kappa$.
This comparison is the identity on each endomorphism spectrum in simplicial degree zero, so it intertwines the length-zero maps defining the two traces.
Consequently,
\[
(c_{\C_\kappa})_*\tau_{X_\kappa}^{\toptr}(f_\kappa)=\tau_{X_\kappa}(f_\kappa).
\]

Over a perfect field, the kernel of Frobenius for a smooth proper dg category can be read off from its topological Hochschild homology as a module over $\THH(\kappa)$.

\begin{theorem}[B\"okstedt; Mathew]\label{thm:thh-inputs}
Let $\kappa$ be a perfect field of characteristic $p$.
\begin{enumerate}
\item There are calculations
\[
\pi_*\THH(\kappa)=\kappa[\sigma],\quad |\sigma|=2,
\qquad
\pi_*\bigl(\THH(\kappa)^{tC_p}\bigr)=\kappa[v,v^{-1}],\quad |v|=2.
\]
The Frobenius acts by $a\mapsto a^p$ on coefficients and sends $\sigma$ to $v$.
\item In the category of circle-equivariant $\THH(\kappa)$-modules, $H\kappa$ belongs to the thick subcategory generated by $\THH(\kappa)$.
\item If $\C_\kappa$ is smooth and proper, then $\THH(\C_\kappa)$ is a perfect $\THH(\kappa)$-module, and Frobenius induces an equivalence
\begin{equation}\label{eq:frobenius-localization}
\THH(\C_\kappa)[\sigma^{-1}]\xrightarrow{\ \sim\ }\THH(\C_\kappa)^{tC_p}.
\end{equation}
This equivalence is semilinear over the base-field Frobenius.
\item For such $\C_\kappa$, the noncommutative Hodge-to-de Rham spectral sequence degenerates if and only if $\pi_*\THH(\C_\kappa)$ is $\sigma$-torsion-free.
\end{enumerate}
\end{theorem}

For the coefficient calculation in~(i), see \cite[Theorem~2.9 and Example~2.14]{9}.
Mathew uses~(ii) in the proof of \cite[Proposition~2.13]{9} and proves~(iii) and~(iv) in \cite[Propositions~2.15 and~3.4(2)]{9}.

By \eqref{eq:frobenius-localization}, the kernel of $(\varphi_{\C_\kappa})_*$ consists precisely of the classes killed by a power of $\sigma$.
If the noncommutative Hodge-to-de Rham spectral sequence degenerates, (iv) shows that this kernel is zero.
It will therefore suffice to prove that Frobenius kills the topological Hochschild trace.
In \S~\ref{subsec:degeneration-specialization} we recall the interpretation of Hodge-to-de Rham degeneration in terms of the circle action on Hochschild homology and prove degeneration under specialization.

\subsection{The weight of the Frobenius image}

Let $\mathrm{Sp}$ denote the $\infty$-category of spectra and $\mathrm{Sp}^{\mathrm{gr}}=\operatorname{Fun}(\Z^{\mathrm{disc}},\mathrm{Sp})$ its category of graded objects, with the additive Day convolution tensor product.
Its unit $\Sph^{\mathrm{gr}}$ is the sphere spectrum in weight zero.
The forgetful functor $U:\mathrm{Sp}^{\mathrm{gr}}\to\mathrm{Sp}$ is given by $U(M)=\bigoplus_{w\in\Z}M_{(w)}$.
It preserves colimits and is symmetric monoidal \cite[Remark~5.39]{AMMN22}.

Let $S$ be a nonnegatively weight-graded dg $\kappa$-algebra.
Extending its grading by zero in negative weights makes $S$ an associative algebra in $\mathrm{Sp}^{\mathrm{gr}}$.
We also write $S$ for the underlying ungraded algebra $U(S)$.
Since $U$ is symmetric monoidal and preserves geometric realizations, it carries the graded cyclic bar construction defining $\HH(S/\Sph^{\mathrm{gr}})$ to the cyclic bar construction in spectra.
We thus have a circle-equivariant equivalence
\[
U\,\HH(S/\Sph^{\mathrm{gr}})\simeq\THH(S).
\]
Write $\THH(S)_{(w)}$ for the weight-$w$ component of $\HH(S/\Sph^{\mathrm{gr}})$.

The graded refinement of the Nikolaus--Scholze Tate diagonal \cite[Definition~III.1.4]{10} gives natural Frobenius maps \cite[Proposition~A.5, Corollary~A.9 and Example~A.10]{AMMN22}
\[
\varphi^{\mathrm{gr}}_{p,w}\colon
\THH(S)_{(w)}\longrightarrow\THH(S)_{(pw)}^{tC_p}.
\]
These maps are circle-equivariant for the residual action on the target.
For each weight, their compatibility with $U$ gives a commutative square relating the graded Frobenius maps and the cyclotomic Frobenius on $\THH(S)$ \cite[Corollary~A.15 and Example~A.16]{AMMN22}
\begin{equation}\label{eq:weight-diagram}
\begin{tikzcd}[column sep=3.5em,row sep=2.2em]
\THH(S)_{(w)} \arrow[r,"\varphi^{\mathrm{gr}}_{p,w}"] \arrow[d] &
\THH(S)_{(pw)}^{tC_p} \arrow[d]\\
\THH(S) \arrow[r,"\varphi_S"'] & \THH(S)^{tC_p}.
\end{tikzcd}
\end{equation}
The vertical maps are induced by the weight inclusions.

\begin{proposition}\label{lem:frobenius-weight}
Let $x\in S_{(1)}$ be closed of cohomological degree $-m$.
There is a unique class
\[
\alpha_S\in\pi_m\bigl(\HH(S/\kappa)_{(p)}^{tC_p}\bigr)
\]
whose image in $\pi_m(\HH(S/\kappa)^{tC_p})$ is
$(c_S^{tC_p})_*\varphi_S\bigl(\tau_S^{\toptr}(x)\bigr)$.
If $S$ acts on $X_\kappa\in\C_\kappa$ with $x\mapsto f_\kappa$, the image of $\alpha_S$ in $\pi_m(\HH(\C_\kappa/\kappa)^{tC_p})$ is
\[
(c_{\C_\kappa}^{tC_p})_*\varphi_{\C_\kappa}\bigl(\tau_{X_\kappa}^{\toptr}(f_\kappa)\bigr).
\]
\end{proposition}

\begin{proof}
Since $\THH(\kappa)$ has weight zero, extension of scalars along its augmentation preserves weights.
We use $c_S$ also for its restriction to each weight.
Define $\alpha_S$ as the image of $[x]$ under the map on $\pi_m$ induced by the composite
\[
S_{(1)}\longrightarrow\THH(S)_{(1)}
\xrightarrow{\ \varphi^{\mathrm{gr}}_{p,1}\ }
\THH(S)_{(p)}^{tC_p}
\xrightarrow{\ c_S^{tC_p}\ }
\HH(S/\kappa)_{(p)}^{tC_p},
\]
where the first arrow is the length-zero map.
Taking $w=1$ in \eqref{eq:weight-diagram} and composing with $c_S^{tC_p}$ shows that $\alpha_S$ maps to $(c_S^{tC_p})_*\varphi_S(\tau_S^{\toptr}(x))$ in $\pi_m(\HH(S/\kappa)^{tC_p})$.

The projection onto weight $p$ is a $C_p$-equivariant retraction of the inclusion $\HH(S/\kappa)_{(p)}\to\HH(S/\kappa)$.
It remains a retraction after the Tate construction, so the inclusion induces a split injection on $\pi_m$.
This proves uniqueness.
The formula for the image of $\alpha_S$ under the action functor $\Perf(S)\to\C_\kappa$ follows from the naturality of Frobenius, the comparison $c$, and the topological Hochschild trace.
\end{proof}

The degree-$p$ covering of the circle lifts the one-point configuration defining the length-zero trace to $p$ points.
In the construction of Ayala--Mazel-Gee--Rozenblyum \cite[Theorem~B(2), \S~3.8, (38)--(40), and \S~4.4]{AMGR17}, the Tate diagonal is followed by the Tate construction of the canonical $C_p$-equivariant map $S^{\otimes_{\Sph}p}\to\THH(S)$ associated to these points.
On restricting each tensor factor to $S_{(1)}$, this map factors through $\THH(S)_{(p)}$.
Thus each of the $p$ points contributes one to the weight of the class defining $\alpha_S$.

A $p$-typical cyclotomic spectrum is a circle spectrum $Z$ equipped with a circle-equivariant map $Z\to Z^{tC_p}$, with the residual action as in \eqref{eq:frobenius}.
For an integer $b\ge1$, define the circle spectrum
\begin{equation}\label{eq:cyclotomic-tail}
Z_{\ge b}=\bigoplus_{w\ge b}\THH(S)_{(w)}.
\end{equation}
For each $w\ge b$, compose the graded Frobenius with the Tate construction of the inclusion of weight $pw$:
\[
\THH(S)_{(w)}\xrightarrow{\ \varphi^{\mathrm{gr}}_{p,w}\ }
\THH(S)_{(pw)}^{tC_p}\longrightarrow Z_{\ge b}^{tC_p}.
\]
Since $pw\ge b$, these maps define a Frobenius on $Z_{\ge b}$ by the universal property of the direct sum.
The compatibility in \eqref{eq:weight-diagram} makes $Z_{\ge b}\to\THH(S)$ a map of cyclotomic spectra.
This construction uses the Tate functor on the individual inclusions into the sum.

\subsection{Equivariant degree bounds}

The weight-$p$ class of Proposition~\ref{lem:frobenius-weight} maps to the target through the Tate construction of
\[
\HH(S/\kappa)_{(p)}\longrightarrow
\HH(S/\kappa)\xrightarrow{\ \HH(F_\kappa)\ }
\HH(\C_\kappa/\kappa),
\]
where $F_\kappa:\Perf(S)\to\C_\kappa$ is the action functor.
A lower degree bound on the source and an upper degree bound on the target make this composite equivariantly null.

\begin{lemma}\label{lem:degree-separation}
Let $Z\to Y$ be a map of $H\kappa$-modules with $\kappa$-linear $C_p$-actions.
Suppose that $Z$ is $L$-connective and $\pi_iY=0$ for $i>N$.
If $L>N$, the map is $C_p$-equivariantly null, and its Tate construction induces zero on every homotopy group.
\end{lemma}

\begin{proof}
The pointwise $t$-structure on $\operatorname{Fun}(BC_p,\operatorname{Mod}_{H\kappa})$ places $Z$ in degrees at least $L$ and $Y$ in degrees at most $N$.
Orthogonality gives the equivariant nullhomotopy.
Applying the Tate functor gives the second assertion.
\end{proof}

\subsection{Injectivity after extension of scalars}

Relative Hochschild homology has a $\kappa$-linear circle action, so the preceding lemma applies after extending scalars to $H\kappa$.
To deduce vanishing of the Frobenius image in $\THH(\C_\kappa)^{tC_p}$, we use Theorem~\ref{thm:thh-inputs}(ii) to show that the scalar extension map is injective on homotopy groups after applying the Tate construction.

\begin{lemma}\label{lem:scalar-injective}
For every circle-equivariant $\THH(\kappa)$-module $T$, the natural map
\begin{equation}\label{eq:scalar-injective}
T^{tC_p}\longrightarrow
\bigl(T\otimes_{\THH(\kappa)}H\kappa\bigr)^{tC_p}
\end{equation}
is split injective as a map of $\THH(\kappa)^{tC_p}$-modules after forgetting the residual circle action. In particular, it is injective on all homotopy groups.
\end{lemma}

\begin{proof}
Exactness and lax symmetric monoidality of the Tate construction give a natural map
\begin{equation}\label{eq:tate-projection}
T^{tC_p}\otimes_{\THH(\kappa)^{tC_p}}(H\kappa)^{tC_p}
\longrightarrow
\bigl(T\otimes_{\THH(\kappa)}H\kappa\bigr)^{tC_p}.
\end{equation}
To see that this map is an equivalence, fix $T$ and replace $H\kappa$ on both sides by a variable circle-equivariant $\THH(\kappa)$-module.
Both functors are exact and preserve retracts.
Hence the modules for which the comparison is an equivalence form a thick subcategory.
It contains $\THH(\kappa)$, since at the unit the comparison identifies with the identity of $T^{tC_p}$.
By Theorem~\ref{thm:thh-inputs}(ii), it contains $H\kappa$, proving that \eqref{eq:tate-projection} is an equivalence.

For the trivial action, $\pi_0((H\kappa)^{tC_p})=\widehat H^0(C_p;\kappa)=\kappa$, so $(H\kappa)^{tC_p}\ne0$.
Every nonzero homogeneous element of $\pi_*(\THH(\kappa)^{tC_p})=\kappa[v,v^{-1}]$ is invertible.
The unital map
\[
\pi_*(\THH(\kappa)^{tC_p})\longrightarrow
\pi_*\bigl((H\kappa)^{tC_p}\bigr)
\]
induced by the augmentation is injective, since its kernel is a homogeneous ideal and $(H\kappa)^{tC_p}\ne0$.
Now forget the residual circle action.
Since $\pi_*(\THH(\kappa)^{tC_p})$ is a graded field, we can choose a homogeneous basis of $\pi_*\bigl((H\kappa)^{tC_p}\bigr)$ over it that contains the unit.
Represent each basis element by a module map from a suspension of $\THH(\kappa)^{tC_p}$, taking the augmentation $\THH(\kappa)^{tC_p}\to(H\kappa)^{tC_p}$ itself for the unit.
The direct sum of these maps induces an isomorphism on homotopy groups and is therefore an equivalence of $\THH(\kappa)^{tC_p}$-modules onto $(H\kappa)^{tC_p}$.
Projection onto the summand for the unit is a module retraction of the augmentation.

Tensor the retraction with $T^{tC_p}$.
By naturality of \eqref{eq:tate-projection}, the map induced by $\THH(\kappa)^{tC_p}\to(H\kappa)^{tC_p}$ identifies with \eqref{eq:scalar-injective}, so the tensor product gives the required splitting.
\end{proof}

\subsection{A criterion for trace vanishing}

Lemmas~\ref{lem:degree-separation} and~\ref{lem:scalar-injective} give a trace criterion using only the relative Hochschild complex in weight $p$.
When the connectivity of the absolute topological Hochschild summands grows with the weight, we obtain a stronger criterion from the fiber of Frobenius.

\begin{lemma}\label{lem:frobenius-fiber}
Let $\A$ be a smooth proper dg category over a perfect field $\kappa$ of characteristic $p>0$.
If $N\in\Z$ and $\HH_i(\A/\kappa)=0$ for $i>N$, then the underlying spectrum of the circle-equivariant Frobenius fiber satisfies
\begin{equation}\label{eq:frobenius-fiber-bound}
\operatorname{fib}(\varphi_\A)\in\mathrm{Sp}_{\le N-3}.
\end{equation}
\end{lemma}

\begin{proof}
After forgetting circle actions, the equivalence $\THH(\kappa)/\sigma\simeq H\kappa$ and \eqref{eq:relative-hh} give a cofiber sequence
\begin{equation}\label{eq:sigma-cofiber}
\Sigma^2\THH(\A)\xrightarrow{\ \sigma\ }\THH(\A)
\longrightarrow\HH(\A/\kappa).
\end{equation}
Its homotopy exact sequence contains
\[
\HH_{j+3}(\A/\kappa)\longrightarrow\pi_j\THH(\A)
\xrightarrow{\ \sigma\ }\pi_{j+2}\THH(\A)
\longrightarrow\HH_{j+2}(\A/\kappa).
\]
Multiplication by $\sigma$ is therefore injective for $j>N-3$ and surjective for $j>N-2$.
The localization map in degree $j$ is the map from $\pi_j\THH(\A)$ to the filtered colimit of these multiplication maps.
It is injective for $j>N-3$ and surjective for $j>N-2$.
By Theorem~\ref{thm:thh-inputs}(iii), Frobenius has the same injectivity and surjectivity properties.
For $i>N-3$, the fiber exact sequence uses surjectivity in degree $i+1$ and injectivity in degree $i$, and gives $\pi_i\operatorname{fib}(\varphi_\A)=0$.
This computes the underlying bound on the fiber of the circle-equivariant map \eqref{eq:frobenius}; the cofiber sequence \eqref{eq:sigma-cofiber} was used only after forgetting the circle action.
\end{proof}

We will also use the $t$-structure on $p$-typical cyclotomic spectra constructed by Antieau--Nikolaus \cite[Theorem~1]{AN21}.
Connectivity in this $t$-structure is detected on the underlying spectrum.
For a smooth proper dg category $\A/\kappa$, choose $e\ge0$ such that $\THH(\A)$ is $(-e)$-connective as a spectrum; such an $e$ exists by Theorem~\ref{thm:thh-inputs}(iii).
Then \cite[Corollary~5]{AN21}, applied over the perfect field $\kappa$, places $\THH(\A)$ in cyclotomic degrees $[-e,e]$.
This upper bound is taken in the cyclotomic $t$-structure.
The bound \eqref{eq:frobenius-fiber-bound}, by contrast, is an upper bound in the pointwise $t$-structure on circle spectra.

\begin{proposition}\label{prop:charp}
Let $\A$ be a smooth proper dg category over a perfect field $\kappa$ of characteristic $p>0$, and let $N\in\Z$ satisfy $\HH_i(\A/\kappa)=0$ for $i>N$.
Let a nonnegatively weight-graded dg $\kappa$-algebra $S$ act on $X\in\A$, taking a closed weight-one element $x$ of cohomological degree $-m$, with $m\in\Z$, to $f\in\Ext^{-m}_\A(X,X)$.
Assume either of the following:
\begin{enumerate}
\item $\HH(S/\kappa)_{(p)}$ is $L$-connective for an integer $L>N$;
\item for every $w\ge1$, $\THH(S)_{(w)}$ is $L_w$-connective, where the integers $L_w$ are nondecreasing, tend to $+\infty$, and satisfy $L_p>N-3$.
\end{enumerate}
Then
\begin{equation}\label{eq:frobenius-trace-zero}
\varphi_\A\bigl(\tau_X^{\toptr}(f)\bigr)=0,
\end{equation}
so $\tau_X^{\toptr}(f)$ is killed by a power of $\sigma$.
If the noncommutative Hodge-to-de Rham spectral sequence of $\A$ degenerates, then
\[
\tau_X^{\toptr}(f)=0\qquad\text{and}\qquad\tau_X(f)=0.
\]
\end{proposition}

\begin{proof}
Let $F:\Perf(S)\to\A$ be the action functor.
Under assumption~(i), Lemma~\ref{lem:degree-separation} makes the map
\[
\HH(S/\kappa)_{(p)}\longrightarrow\HH(\A/\kappa)
\]
equivariantly null.
Its Tate construction therefore kills the class $\alpha_S$ of Proposition~\ref{lem:frobenius-weight}.
The naturality statement in that proposition gives
\[
(c_\A^{tC_p})_*\varphi_\A\bigl(\tau_X^{\toptr}(f)\bigr)=0.
\]
Lemma~\ref{lem:scalar-injective} makes $(c_\A^{tC_p})_*$ injective, proving \eqref{eq:frobenius-trace-zero} in this case.

Assume now~(ii), and write
\[
g_w:\THH(S)_{(w)}\longrightarrow\THH(\A)
\]
for the restriction of $\THH(F)$ to weight $w$.
The graded Frobenius square \eqref{eq:weight-diagram} and naturality give a commutative square of circle spectra
\begin{equation}\label{eq:assembled-diagram}
\begin{tikzcd}[column sep=3.2em,row sep=2.3em]
\THH(S)_{(w)}\arrow[r,"\varphi^{\mathrm{gr}}_{p,w}"]\arrow[d,"g_w"']&
\THH(S)_{(pw)}^{tC_p}\arrow[d,"g_{pw}^{tC_p}"]\\
\THH(\A)\arrow[r,"\varphi_\A"']&\THH(\A)^{tC_p}.
\end{tikzcd}
\end{equation}
Choose $e$ as above, and then choose $b\ge1$ with $L_b>e$.
The sum of the source weights at least $b$ is a cyclotomic spectrum by \eqref{eq:cyclotomic-tail} and is $L_b$-connective in the cyclotomic $t$-structure.
Its map to $\THH(\A)$ is null by cyclotomic orthogonality.
After forgetting the cyclotomic structure, it remains circle-equivariantly null.
In particular, $g_{p^r}$ is circle-equivariantly null for any finite $r\ge1$ with $p^r\ge b$.

If $r=1$, the map $g_p$ is already null.
For $r>1$, descend through $w=p^{r-1},\ldots,p$.
If $g_{pw}$ is circle-equivariantly null, the square \eqref{eq:assembled-diagram} gives a circle-equivariant factorization
\[
\THH(S)_{(w)}\longrightarrow\operatorname{fib}(\varphi_\A)
\longrightarrow\THH(\A)
\]
of $g_w$.
For every weight in this descent, $w\ge p$, so $L_w\ge L_p>N-3$.
The pointwise $t$-structure on $\operatorname{Fun}(BS^1,\mathrm{Sp})$ and Lemma~\ref{lem:frobenius-fiber} make the factorization null.
The finite descent proves that $g_p$ is circle-equivariantly null.
Taking $w=1$ in \eqref{eq:assembled-diagram} and applying it to the weight-one class $\tau_S^{\toptr}(x)$ now proves \eqref{eq:frobenius-trace-zero}.

In either case, Theorem~\ref{thm:thh-inputs}(iii) identifies the kernel of Frobenius on homotopy groups with the $\sigma$-torsion.
Under degeneration, part~(iv) makes this torsion zero.
The Hochschild trace is the image of the topological Hochschild trace under $c_\A$, so it vanishes as well.
\end{proof}

We next pass the source bounds from relative Hochschild homology to absolute topological Hochschild homology.

\begin{lemma}\label{lem:source-thh-connectivity}
Let $S$ be a nonnegatively weight-graded dg $\kappa$-algebra whose underlying spectrum is connective.
For integers $w\ge0$ and $L$, if $\HH(S/\kappa)_{(w)}$ is $L$-connective, then $\THH(S)_{(w)}$ is $L$-connective.
\end{lemma}

\begin{proof}
The absolute cyclic bar construction and its weight summands are connective, since smash products of connective spectra and their geometric realizations are connective.
The coefficient algebra $\THH(\kappa)$ has weight zero.
Thus, after forgetting circle actions, \eqref{eq:relative-hh} gives a cofiber sequence in each weight,
\[
\Sigma^2\THH(S)_{(w)}\xrightarrow{\ \sigma\ }\THH(S)_{(w)}
\longrightarrow\HH(S/\kappa)_{(w)}.
\]
For $i<L$, its exact sequence expresses $\pi_i\THH(S)_{(w)}$ as an image of $\pi_{i-2}\THH(S)_{(w)}$.
Induction from the lower bound proves the required vanishing.
\end{proof}

\begin{corollary}\label{cor:source-trace}
Let $\A/\kappa$ be smooth and proper, where $\kappa$ is perfect of characteristic $p>0$, and let $N\in\Z$ satisfy $\HH_i(\A/\kappa)=0$ for $i>N$.
For $X\in\A$, each of the following conditions implies \eqref{eq:frobenius-trace-zero}:
\begin{enumerate}
\item $f\in\Ext^{-m}_\A(X,X)$, $m>0$, and $pm>N-3$;
\item $f\in\End_{H^0(\A)}(X)$, $f^n=0$ for an integer $n\ge2$, and
\begin{equation}\label{eq:nilpotent-prime-bound}
\ceil{\frac{p-n+1}{2n-1}}>N-3,
\qquad\text{equivalently}\qquad
p>(2n-1)(N-3)+n-1;
\end{equation}
\item $f\in\Ext^{-m}_\A(X,X)$, $m\ge0$, $\Ext^i_\A(X,X)=0$ for $i<-m$, and
\begin{equation}\label{eq:square-zero-prime-bound}
p(m+1)-1>N-3,
\end{equation}
with the additional assumption $f^2=0$ when $m=0$.
\end{enumerate}
In each case the topological Hochschild trace is $\sigma$-torsion.
If the noncommutative Hodge-to-de Rham spectral sequence of $\A$ degenerates, both the topological Hochschild trace and the Hochschild trace vanish.
\end{corollary}

\begin{proof}
Use the free source \eqref{eq:negative-source} in~(i), the source $S_n$ of \eqref{eq:nilpotent-source} with a chosen nullhomotopy in~(ii), and the derived square-zero action of Lemma~\ref{lem:lowest-square-zero} in~(iii).
All three source algebras are connective.
Proposition~\ref{prop:weight-bound}, Lemma~\ref{lem:square-zero-weight}, and Lemma~\ref{lem:source-thh-connectivity} give the respective absolute bounds
\[
L_w=wm,\qquad
L_w=\ceil{\frac{w-n+1}{2n-1}},\qquad
L_w=w(m+1)-1.
\]
For positive integer weights these bounds are nondecreasing and tend to infinity.
They satisfy $L_p>N-3$ under the displayed hypotheses, so Proposition~\ref{prop:charp}(ii) applies.
For the middle bound, the equivalence in \eqref{eq:nilpotent-prime-bound} follows because $N-3$ is an integer.
\end{proof}

\subsection{Calabi--Yau categories under degeneration}

If negative Hochschild cohomology is nonzero, its lowest-degree classes act on the diagonal through a square-zero source.
Applying the trace criteria to these classes and to degree-zero nilpotents proves Theorem~\ref{thm:cy-fixed-prime}.

\begin{theorem}\label{thm:charp-cy}
Let $\kappa$ be a perfect field of characteristic $p>0$, and let $\C\ne0$ be a smooth proper $\kappa$-linear dg category with a weak $d$-Calabi--Yau structure.
Suppose that its noncommutative Hodge-to-de Rham spectral sequence degenerates.
Then:
\begin{enumerate}
\item $d\ge0$.
If $d=0$, $\C$ is Morita equivalent to a finite-dimensional separable semisimple $\kappa$-algebra.
\item If $p>d$, then
\[
\HH^q(\C)=0\quad(q\notin[0,2d]),
\qquad
\HH_i(\C)=0\quad(i\notin[-d,d]).
\]
The groups $\HH^0(\C)$, $\HH^{2d}(\C)$, $\HH_d(\C)$, and $\HH_{-d}(\C)$ are nonzero.
\item If $p>2d-2$, the commutative algebra $\HH^0(\C)$ is finite \'etale over $\kappa$.
\end{enumerate}
\end{theorem}

\begin{proof}
Smoothness and properness make the Hochschild groups finite-dimensional in total.
Set
\begin{equation}\label{eq:charp-extreme-degrees}
m=-\min\{q:\HH^q(\C)\ne0\},
\qquad
M=\max\{i:\HH_i(\C)\ne0\}.
\end{equation}
The identity of the nonzero diagonal gives $m\ge0$.
By \eqref{eq:hh-serre}, the largest cohomological degree is $2d+m$, and \eqref{eq:CY-HH-comparison} gives $M=d+m$.
If $m=0$, these identities imply $d\ge0$, the support intervals in~(ii), and nonvanishing at their endpoints.

Put $\mathcal D=\Perf(\C^\op\otimes_\kappa\C)$.
This category is smooth and proper, and K\"unneth gives the upper Hochschild homological bound $N=2M$.
Its Hodge-to-de Rham spectral sequence also degenerates.
Indeed, for a perfect circle module over a field, degeneration is equivalent to trivializability of the circle action \cite[\S~3, discussion preceding Definition~3.1]{9}, as recalled in \S~\ref{subsec:degeneration-specialization}.
Reversing cyclic words identifies the action for $\C^\op$ with the action for $\C$ pulled back along inversion of the circle, so trivializability is preserved by passage to the opposite.
The circle-equivariant K\"unneth equivalence
\[
\HH(\mathcal D/\kappa)\simeq
\HH(\C^\op/\kappa)\otimes_\kappa\HH(\C/\kappa)
\]
then gives a trivializable action for $\mathcal D$.
This equivalence follows by applying the symmetric monoidal cyclic bar construction to the tensor product and then using Morita invariance.

Suppose $m>0$, and choose $0\ne\alpha\in\HH^{-m}(\C)$.
As an endomorphism of $\Delta_\C\in\mathcal D$, it satisfies the lower Ext hypothesis of Lemma~\ref{lem:lowest-square-zero}.
Its trace is nonzero by Lemma~\ref{lem:diagonal-injective}.
Consequently the sufficient condition in Corollary~\ref{cor:source-trace}(iii) must fail for $N=2(d+m)$, giving
\begin{equation}\label{eq:charp-cy-inequality}
p(m+1)-1\le2(d+m)-3,
\qquad\text{equivalently}\qquad
(p-2)m+p\le2d-2.
\end{equation}
Since $m\ge1$ and $p\ge2$, the left side of the second inequality is at least $2p-2$.
Thus $m>0$ forces $d\ge p$.
Together with the case $m=0$, this proves $d\ge0$ for every prime and proves~(ii) whenever $p>d$.

Suppose $p>2d-2$.
Since $d\ge0$ and $p\ge2$, this implies $p>d$: for $d\ge2$ use $2d-2\ge d$, and for $d=0,1$ use $p\ge2$.
Part~(ii) therefore gives $\HH^{<0}(\C)=0$.
If $\HH^0(\C)$ contained a nonzero nilpotent, its last nonzero power would give a nonzero class $\alpha$ with $\alpha^2=0$.
Apply Corollary~\ref{cor:source-trace}(iii) to this endomorphism of the diagonal, with $m=0$ and $N=2d$.
The required inequality is $p-1>2d-3$, which holds by assumption.
The trace vanishes, contradicting Lemma~\ref{lem:diagonal-injective}.
Hence $\HH^0(\C)$ is reduced.
It is finite-dimensional and commutative, and $\kappa$ is perfect, so it is finite \'etale.
This proves~(iii).

Finally suppose $d=0$.
By~(ii), $\HH_i(\C)=0$ for $i\ne0$, so we can use $N=0$ with target $\C$ itself.
Let $X$ be any object and let $f\in\End_{H^0(\C)}(X)$ satisfy $f^n=0$, with $n\ge2$.
For every positive weight $w$,
\[
\ceil{\frac{w-n+1}{2n-1}}\ge0.
\]
Thus Corollary~\ref{cor:source-trace}(ii) applies for every prime and gives $\tau_X(f)=0$.
Write $B_X=\End_{H^0(\C)}(X)$ and let $J_X$ be its Jacobson radical.
For $a\in J_X$ and $b\in B_X$, the element $ab$ belongs to the nilpotent ideal $J_X$, so Lemma~\ref{lem:cy-functional} gives
\[
\Tr_X(ab)=t_\C\bigl(\tau_X(ab)\bigr)=0.
\]
The weak $0$-Calabi--Yau structure makes $(a,b)\mapsto\Tr_X(ab)$ nondegenerate.
Therefore $J_X=0$ for every $X$.
Lemma~\ref{lem:semisimple-endomorphisms} gives the classification in~(i).
\end{proof}

\section{Reduction to positive characteristic}\label{sec:reduction}

We prove trace vanishing in characteristic zero by applying Proposition~\ref{prop:charp} on a fiber of large positive characteristic.
For this reduction we choose a finitely generated $\Z$-subalgebra $R\subset k$, a smooth proper dg $R$-algebra $A_R$, and a $k$-linear Morita equivalence
\[
\Perf(A_R\otimes_R k)\simeq\C.
\]
We also choose a perfect $A_R$-module $X_R$ and a homogeneous endomorphism class $f_R$ of the same degree as $f$.
Under the equivalence above, we require an identification of $X_R\otimes_R k$ with $X$ that carries $f_R\otimes_R k$ to $f$.
Given a field $\kappa$ and a ring homomorphism $R\to\kappa$, we define the specializations by
\begin{equation}\label{eq:field-specializations}
\C_\kappa=\Perf(A_R\otimes_R\kappa),\qquad
X_\kappa=X_R\otimes_R\kappa,\qquad
f_\kappa=f_R\otimes_R\kappa.
\end{equation}
The tensor products are derived, and $f_R\otimes_R\kappa$ denotes the image of $f_R$ under extension of scalars.

After localizing $R$, we can make all the groups $\HH_i(A_R/R)$ finite free.
Their nonzero degrees then give a uniform Hochschild bound on the field fibers, and Corollary~\ref{cor:degeneration-fibers} carries Hodge-to-de Rham degeneration from characteristic zero to each fiber.
If the original trace is nonzero, a further localization keeps it nonzero on every fiber, in particular on one where the positive-characteristic criterion forces it to vanish.

\subsection{Base change for Hochschild homology}

\begin{lemma}\label{lem:hh-basechange}
Let $R$ be a commutative ring and $A_R$ a smooth proper dg $R$-algebra. Then $\HH(A_R/R)$ is perfect over $R$. For every commutative $R$-algebra $R'$ there is a natural equivalence
\[
\HH(A_R/R)\otimes_R R'
\simeq\HH(A_R\otimes_R R'/R').
\]
The Hochschild traces of perfect modules commute with this equivalence.
\end{lemma}

\begin{proof}
The tensor trace functor sends the free $A_R^\op\otimes_R A_R$-module of rank one to $A_R$ and preserves shifts, finite direct sums, mapping cones, and direct summands.
Since the diagonal is perfect over $A_R^\op\otimes_R A_R$ and $A_R$ is perfect over $R$, $\HH(A_R/R)$ is perfect over $R$.
The displayed equivalence follows because extension of scalars commutes with the derived tensor products defining Hochschild chains.
It also preserves length-zero chains, which represent the traces of endomorphisms.
\end{proof}

If $R$ is a noetherian domain, Lemma~\ref{lem:hh-basechange} shows that the modules $\HH_i(A_R/R)$ are finitely generated and vanish outside a finite range.
By generic freeness \cite[Tag~051R]{StacksProject}, we can invert a single nonzero element of $R$ so that these modules are all finite free.
A perfect complex with projective homology splits in the derived category as the direct sum of its homology modules placed in their respective degrees.
After this localization, the formation of $\HH_i(A_R/R)$ therefore commutes with extension of scalars to any field over $R$, and the same degrees occur on every fiber.

\subsection{Degeneration under specialization}\label{subsec:degeneration-specialization}

To prove the specialization result, we first study circle actions on derived modules.
Let $R$ be a commutative ring and write $\operatorname{Mod}_R$ for the stable $\infty$-category of $R$-modules.
A \emph{circle module over $R$} is an object of
\[
\operatorname{Mod}_R^{BS^1}=\operatorname{Fun}(BS^1,\operatorname{Mod}_R).
\]
Its circle action is trivializable if the corresponding functor is equivalent to a constant functor.
We regard an $R$-module as a circle module by placing it in degree zero with trivial action.
For a circle module $M$, we write $\pi_i(M)$ for the $i$th homotopy group of its underlying $R$-module.
In this subsection, $\Hom$ denotes morphisms in the homotopy category.

The pointwise $t$-structure on $\operatorname{Mod}_R^{BS^1}$ has heart equivalent to the abelian category of $R$-modules, since $BS^1$ is simply connected.
In particular, the homological Postnikov truncations fit into fiber sequences (see \cite[Remark~1.2.1.8 and Definition~1.2.1.11]{LurieHA})
\begin{equation}\label{eq:circle-postnikov}
\pi_n(M)[n]\longrightarrow\tau_{\le n}M\longrightarrow
\tau_{\le n-1}M\xrightarrow{\delta_n}\pi_n(M)[n+1].
\end{equation}
The extension of scalars along a ring homomorphism $R\to R'$ is defined pointwise and preserves fiber sequences and trivial actions.

\begin{lemma}\label{lem:circle-truncations}
Let $M$ be a circle module over $R$ whose homotopy groups are bounded and finitely generated projective over $R$.
For every commutative $R$-algebra $R'$, extension of scalars takes the Postnikov tower of $M$ to that of $M\otimes_R R'$; in particular, $\pi_i(M\otimes_R R')\cong\pi_i(M)\otimes_R R'$.
\end{lemma}

\begin{proof}
By projectivity of the homotopy groups, the underlying modules of $\tau_{\ge n+1}M$ and $\tau_{\le n}M$ split as sums of their shifted homotopy groups.
Thus tensoring with $R'$ preserves their respective homological bounds.
It follows that the image of the truncation fiber sequence $\tau_{\ge n+1}M\to M\to\tau_{\le n}M$ under extension of scalars is the truncation fiber sequence of $M\otimes_R R'$, which proves the assertion.
\end{proof}

\begin{lemma}\label{lem:circle-maps}
Let $P,Q$ be finitely generated projective $R$-modules and let $i,j\in\Z$.
There is an isomorphism
\begin{equation}\label{eq:circle-maps}
\Hom_{\operatorname{Mod}_R^{BS^1}}(P[i],Q[j])
\cong H^{j-i}(BS^1;\Hom_R(P,Q)),
\end{equation}
natural with respect to extension of scalars.
If $R\hookrightarrow R'$ is injective, then extension of scalars induces an injection on these morphism groups.
\end{lemma}

\begin{proof}
By the adjunction between colimits over $BS^1$ and the constant functor, the mapping spectrum between constant functors is the homotopy fixed point spectrum of the underlying mapping spectrum with trivial action.
The mapping spectrum from $P$ to $Q$ is concentrated in degree zero, with homotopy group $\Hom_R(P,Q)$, which gives \eqref{eq:circle-maps}.
The space $BS^1\simeq\mathbb{CP}^{\infty}$ has one cell in each nonnegative even dimension and no odd-dimensional cells \cite[Example~0.6]{HatcherAT}.
Its cohomology with coefficients in $\Hom_R(P,Q)$ is therefore a copy of $\Hom_R(P,Q)$ in each nonnegative even degree and zero otherwise, naturally in the coefficients.
By finite projectivity, $\Hom_R(P,Q)$ is projective and its formation commutes with extension of scalars, so it injects into $\Hom_{R'}(P\otimes_R R',Q\otimes_R R')$.
This proves the lemma.
\end{proof}

\begin{proposition}\label{prop:circle-trivialization}
Let $R\hookrightarrow R'$ be an injective homomorphism of commutative rings and let $M$ be a circle module over $R$ whose homotopy groups are bounded and finitely generated projective over $R$.
If the circle action on $M\otimes_R R'$ is trivializable, there is a circle-equivariant equivalence
\[
M\simeq\bigoplus_i\pi_i(M)[i]
\]
with trivial circle action on the right.
In particular, the circle action on $M\otimes_R R''$ is trivializable for every commutative $R$-algebra $R''$.
\end{proposition}

\begin{proof}
We prove by induction on $n$ that there is an equivariant splitting
\[
\tau_{\le n}M\simeq\bigoplus_{i\le n}\pi_i(M)[i]
\]
with trivial action on the right. For $n\ll0$, both sides are zero.
Given the splitting for $n-1$, the connecting morphism $\delta_n$ in \eqref{eq:circle-postnikov} is a class in the finite direct sum
\[
\bigoplus_{i<n} H^{n+1-i}(BS^1;\Hom_R(\pi_i(M),\pi_n(M))).
\]
By Lemma~\ref{lem:circle-maps}, this group injects into the corresponding group over $R'$.
By Lemma~\ref{lem:circle-truncations}, the image of $\delta_n$ is the connecting morphism in the Postnikov tower of $M\otimes_R R'$.
Since the latter circle module has trivializable action and projective homotopy groups, its Postnikov tower splits equivariantly.
Thus the image of $\delta_n$ vanishes, so $\delta_n=0$ over $R$ and \eqref{eq:circle-postnikov} splits equivariantly.
This proves the induction step. For $n\gg0$, the truncation is $M$ itself, giving the claimed equivalence.
Extension of scalars preserves this splitting and trivial actions.
\end{proof}

For a smooth proper dg algebra $A$ over a field $k$, its noncommutative Hodge-to-de Rham spectral sequence is the circle Tate spectral sequence
\[
E_2=\HH_*(A/k)[u^{\pm1}]\Longrightarrow\HP_*(A/k),\qquad |u|=-2,
\]
where $\HP_*(A/k)=\pi_*(\HH(A/k)^{tS^1})$.
We follow the indexing convention of \cite[Theorem~1.1 and Definition~3.1]{9}; indexing the cyclic filtration by the powers of $u$ instead gives the Hochschild groups on the $E_1$-page.
For a circle module whose underlying module over a field is perfect, degeneration of the circle Tate spectral sequence is equivalent to trivializability of the circle action \cite[\S~3, discussion preceding Definition~3.1]{9}.
In particular, Hodge-to-de Rham degeneration for $A/k$ is equivalent to trivializability of the action on $\HH(A/k)$.
Kaledin's theorem guarantees degeneration over fields of characteristic zero \cite{7,8}.

\begin{corollary}\label{cor:degeneration-fibers}
Let $R$ be a domain embedded in a field $k$, and let $A_R$ be a smooth proper dg $R$-algebra such that all $\HH_i(A_R/R)$ are finitely generated projective over $R$.
If the Hodge-to-de Rham spectral sequence of $A_R\otimes_R k$ degenerates, then the circle action on $\HH(A_R/R)$ is trivializable, and the Hodge-to-de Rham spectral sequence of $A_R\otimes_R\kappa$ degenerates for every field $\kappa$ over $R$.
\end{corollary}

\begin{proof}
The base-change equivalence of Lemma~\ref{lem:hh-basechange} is circle-equivariant, since extension of scalars is symmetric monoidal and commutes with realization of the cyclic bar construction.
By the same lemma, $\HH(A_R/R)$ is perfect over $R$, so its homotopy groups are bounded.
The degeneration hypothesis over $k$ implies trivializability of the action on $\HH(A_R/R)\otimes_R k$.
Proposition~\ref{prop:circle-trivialization} gives trivializability over $R$ and after extension of scalars to $\kappa$.
Applying the degeneration criterion to $\HH(A_R\otimes_R\kappa/\kappa)$ proves the corollary.
\end{proof}

\subsection{Preserving a nonzero trace}

We choose the ring of definition so that a nonzero trace survives on every field fiber.
For a nilpotent endomorphism $f$ of degree zero, we fix an integer $n\ge2$ with $f^n=0$ before choosing the residue characteristic.

\begin{proposition}\label{prop:spreading}
Let $\C$ be smooth and proper over a characteristic-zero field $k$, let $X\in\C$, and let $f\in\Ext^{-m}_{\C}(X,X)$, where either $m>0$, or $m=0$ and $f$ is nilpotent.
In the latter case, fix an integer $n\ge2$ with $f^n=0$.
There are a finitely generated $\Z$-subalgebra $R\subset k$, a smooth proper dg $R$-algebra $A_R$, a homotopically projective perfect $A_R$-module $X_R$, a class $f_R\in\Ext^{-m}_{A_R}(X_R,X_R)$, and a $k$-linear Morita equivalence
\[
\Phi\colon\Perf(A_R\otimes_R k)\xrightarrow{\sim}\C,
\]
together with an identification $\Phi(X_R\otimes_R k)\simeq X$ in $H^0(\C)$ under which $\Phi(f_R\otimes_R k)=f$.
Furthermore, we can choose the data so that:
\begin{enumerate}
\item for the dg $R$-algebra $S$ given by the presentation \eqref{eq:negative-source} when $m>0$ and by \eqref{eq:nilpotent-source} when $m=0$, with coefficients in $R$ in either case, there is an action $S\to\End_{A_R}(X_R)$ sending $x$ to a closed representative of $f_R$;
\item the Hodge-to-de Rham spectral sequence of every $\C_\kappa$ degenerates;
\item there is an integer $M\ge0$ such that $\HH_i(\C_\kappa/\kappa)=0$ for $i>M$ on every field fiber;
\item if $\tau_X(f)\ne0$, then $\tau_{X_\kappa}(f_\kappa)\ne0$ on every field fiber.
\end{enumerate}
After these choices, $\Spec R$ has closed points with finite residue fields of arbitrarily large positive characteristic.
\end{proposition}

\begin{proof}
By Lemma~\ref{lem:generator}, we may present $\C$ by a smooth proper dg algebra $A$.
To\"en's filtered-colimit theorem gives a finitely generated $\Z$-subalgebra $R\subset k$ and a smooth proper dg $R$-algebra $A_R$ with $A_R\otimes_R k\simeq A$ in the homotopy category of dg algebras \cite[Theorem~1]{11}.
Passing to perfect modules yields the equivalence $\Phi$.
The corresponding filtered-colimit equivalence for perfect derived categories lets us descend $X$ and $f$ \cite[property~F4]{11}.
After enlarging $R$ and extending scalars on $A_R$, we obtain $X_R$ and $f_R$ with the specified identifications over $k$.
In the nilpotent case, $f^n=0$ for the chosen exponent $n$, so full faithfulness of the filtered-colimit equivalence ensures that $f_R^n=0$ after a further enlargement of $R$.

Replace $A_R$ by a cofibrant dg algebra model and $X_R$ by a homotopically projective representative.
For $m>0$, a closed representative of $f_R$ defines the free-algebra action in \eqref{eq:negative-source}.
For $m=0$, the $n$th power of a closed representative of $f_R$ admits a degree-$-1$ nullhomotopy in $\End_{A_R}(X_R)$.
The representative and this nullhomotopy define the action in \eqref{eq:nilpotent-source} over $R$, as required in~(i).

The ring $R$ is a noetherian domain because it is a finitely generated $\Z$-subalgebra of $k$.
By the argument after Lemma~\ref{lem:hh-basechange}, we may localize $R$ so that each $\HH_i(A_R/R)$ is finite free.
The finite set of degrees in which these modules are nonzero gives the uniform bound in~(iii).
Over $k$, degeneration follows from Kaledin's theorem.
Corollary~\ref{cor:degeneration-fibers} now proves~(ii).

Consider the trace
\[
\tau_{X_R}(f_R)\in\HH_m(A_R/R),
\]
where we use Morita invariance to identify the Hochschild homology of $\Perf(A_R)$ with that of $A_R$.
By Lemma~\ref{lem:hh-basechange}, the chosen equivalence over $k$ identifies the image of this class with $\tau_X(f)$, and its image on each field fiber is $\tau_{X_\kappa}(f_\kappa)$.
If $\tau_X(f)\ne0$, at least one coordinate of $\tau_{X_R}(f_R)$ in a basis of the finite free module $\HH_m(A_R/R)$ is nonzero.
Invert that coordinate in $R$ and extend scalars on all the data.
The coordinate is now a unit on every field fiber, which proves~(iv), and properties~(i)--(iii) persist under localization.

It remains to find closed points of large residue characteristic.
Each localization inverted only finitely many nonzero elements, so $R$ is still a finitely generated $\Z$-subalgebra of $k$.
Since $k$ has characteristic zero, the inclusion $R\hookrightarrow k$ factors as
\[
R\hookrightarrow\mathbb Q\otimes_{\Z}R\hookrightarrow k.
\]
In particular, $\mathbb Q\otimes_{\Z}R\ne0$, and the generic fiber of $\Spec R\to\Spec\Z$ is nonempty.
By Chevalley's constructibility theorem \cite[Tag~00FE]{StacksProject}, this finite-type morphism has constructible image.
A constructible subset containing the generic point contains an open neighborhood of that point \cite[Tag~0AAW]{StacksProject}.
Every nonempty open subset of $\Spec\Z$ contains all but finitely many closed points, so the fiber over every sufficiently large prime $p$ is nonempty.
Each such fiber is affine and of finite type over $\mathbb F_p$, hence has a closed point whose residue field is a finite extension of $\mathbb F_p$ by Zariski's lemma.
This point is also closed in $\Spec R$, since the fiber over $p$ is closed.
\end{proof}

\subsection{Proof of the trace theorem}

\begin{proof}[Proof of Theorem~\ref{thm:trace}]
Suppose first that $f\in\Ext^{-m}_\C(X,X)$ with $m>0$ has nonzero Hochschild trace.
Apply Proposition~\ref{prop:spreading}, and choose a closed point with finite residue field $\kappa$ of characteristic $p$ so large that $pm>M-3$.
The free source over $\kappa$ acts on $X_\kappa$ with $x\mapsto f_\kappa$.
Degeneration holds on this fiber by Proposition~\ref{prop:spreading}(ii), so Corollary~\ref{cor:source-trace} gives $\tau_{X_\kappa}(f_\kappa)=0$.
This contradicts Proposition~\ref{prop:spreading}(iv).

Now let $f\in\End_{H^0(\C)}(X)$ be nilpotent and suppose its trace is nonzero.
Fix $n\ge2$ with $f^n=0$ and choose a model of the action of $S_n$ over $R$ by Proposition~\ref{prop:spreading}.
Choose a closed point with finite residue field $\kappa$ of characteristic $p$ so large that
\[
\ceil{\frac{p-n+1}{2n-1}}>M-3.
\]
On this fiber the source acts on $X_\kappa$ with $x\mapsto f_\kappa$ and the chosen nullhomotopy of $f_\kappa^n$.
Again degeneration and Corollary~\ref{cor:source-trace} give $\tau_{X_\kappa}(f_\kappa)=0$.
This contradicts nonvanishing on every fiber and proves the second assertion of Theorem~\ref{thm:trace}.
\end{proof}

\section{Geometric tensor indecomposability}\label{sec:indecomposability}

We study tensor decompositions over a field $\Bbbk$ of arbitrary characteristic.
In this section, tensor products, including external products $\boxtimes$, enveloping categories, and linear duals are taken over $\Bbbk$ unless another field is specified.
As in the introduction, a category $\C$ is connected if $\HH^0(\C)=\Bbbk$.
We test geometric tensor indecomposability over an algebraic closure of $\Bbbk$ (Definition~\ref{def:geometric-tensor-indecomposability}).
When $\Bbbk$ is already algebraically closed, this means that in any decomposition into two nonzero factors over $\Bbbk$, one factor is Morita equivalent to $\Bbbk$.
We first show that tensor factors inherit weak Calabi--Yau structures and that their dimensions add.
Vanishing of negative Hochschild cohomology then makes these dimensions nonnegative.
For connected categories, we use the grading and multiplication on Hochschild cohomology to rule out nontrivial decompositions.

\subsection{Calabi--Yau structures on tensor factors}\label{subsec:tensor-factors}

\begin{theorem}[Tensor factors over an arbitrary field]\label{thm:tensor-factors-general}
Let $\C\ne0$ be a smooth proper weak $d$-Calabi--Yau $\Bbbk$-linear dg category, and suppose that
\[
\C\simeq\mathcal A_1\otimes_{\Bbbk}\cdots\otimes_{\Bbbk}\mathcal A_r
\]
with every $\mathcal A_i$ nonzero.
Then:
\begin{enumerate}
\item Each $\mathcal A_i$ is smooth and proper and admits a weak $d_i$-Calabi--Yau structure for a unique integer $d_i$, with
\[
d_1+\cdots+d_r=d.
\]
\item If $\HH^q(\C)=0$ for $q<0$, then every $d_i$ is nonnegative.
\item Under the vanishing hypothesis in~\textup{(ii)}, if $\HH^0(\C)=\Bbbk$, then at most $d$ factors fail to be Morita equivalent to a finite-dimensional central simple $\Bbbk$-algebra.
\end{enumerate}
\end{theorem}

\begin{lemma}\label{lem:tensor-finiteness}
Let $\mathcal A,\mathcal B$ be nonzero dg categories over a field $\Bbbk$. If $\mathcal A\otimes_{\Bbbk}\mathcal B$ is smooth and proper, then both $\mathcal A$ and $\mathcal B$ are smooth and proper.
\end{lemma}

\begin{proof}
Choose objects $A_0\in\mathcal A$ and $B_0\in\mathcal B$ with nonzero identity classes.
The corresponding maps from $\Bbbk$ to $\End_{\mathcal A}(A_0)$ and $\End_{\mathcal B}(B_0)$ split in the derived category of $\Bbbk$-vector spaces, since $\Bbbk$ is a field.
For any $A,A'\in\mathcal A$, the complex
\[
\mathcal A(A,A')\otimes_{\Bbbk}\End_{\mathcal B}(B_0)
\]
is perfect by properness of the tensor product.
Its retract $\mathcal A(A,A')$ is therefore perfect, so $\mathcal A$ is proper.
Interchanging the factors proves properness of $\mathcal B$.

Now evaluate modules over $\mathcal A^e\otimes_{\Bbbk}\mathcal B^e$ at the pair $(B_0,B_0)$ in the $\mathcal B$ variables.
A representable module restricts to a representable $\mathcal A^e$-module tensored with a perfect $\Bbbk$-complex, since $\mathcal B$ is proper.
Restriction thus preserves perfect modules and sends the product diagonal to the perfect $\mathcal A^e$-module
\[
\Delta_{\mathcal A}\otimes_{\Bbbk}\End_{\mathcal B}(B_0).
\]
The diagonal $\Delta_{\mathcal A}$ is a retract, so $\mathcal A$ is smooth. Interchanging the factors proves smoothness of $\mathcal B$.
\end{proof}

To compare the Serre bimodules of the factors, we use the isomorphism \eqref{eq:external-hom} for morphism complexes to prove the following cancellation lemma.

\begin{lemma}\label{lem:external-cancellation}
Let $\mathcal U,\mathcal V$ be proper dg categories over a field $\Bbbk$. Suppose that $P,P'\in\Perf(\mathcal U)$ and $Q,Q'\in\Perf(\mathcal V)$ are nonzero indecomposable objects. An isomorphism
\[
P\boxtimes Q\simeq P'\boxtimes Q'
\]
implies that, for some integer $a$,
\[
P\simeq P'[a],\qquad Q\simeq Q'[-a].
\]
\end{lemma}

\begin{proof}
Let $f\colon P\boxtimes Q\to P'\boxtimes Q'$ be the given isomorphism and let $g=f^{-1}$.
Using the graded K\"unneth isomorphism induced by \eqref{eq:external-hom}, write $f$ and $g$ as finite sums of homogeneous elementary tensors
\[
f=\sum_{a,i}f^{\mathcal U}_{a,i}\otimes f^{\mathcal V}_{a,i},
\qquad
g=\sum_{b,j}g^{\mathcal U}_{b,j}\otimes g^{\mathcal V}_{b,j},
\]
where
\[
\begin{aligned}
f^{\mathcal U}_{a,i}&\in\Ext^a_{\mathcal U}(P,P'),
& f^{\mathcal V}_{a,i}&\in\Ext^{-a}_{\mathcal V}(Q,Q'),\\
g^{\mathcal U}_{b,j}&\in\Ext^b_{\mathcal U}(P',P),
& g^{\mathcal V}_{b,j}&\in\Ext^{-b}_{\mathcal V}(Q',Q).
\end{aligned}
\]
For each degree, $i$ and $j$ index the elementary tensors in the two sums.

Put $E_P=\Ext^0_{\mathcal U}(P,P)$ and $E_Q=\Ext^0_{\mathcal V}(Q,Q)$.
These algebras are finite dimensional and local because $P$ and $Q$ are indecomposable in Hom-finite, idempotent-complete categories.
Consider the component of $gf=1_{P\boxtimes Q}$ in the bidegree $(0,0)$ summand $E_P\otimes_{\Bbbk} E_Q$.
The composite of the $(b,j)$ summand of $g$ with the $(a,i)$ summand of $f$ has bidegree $(a+b,-a-b)$ and Koszul sign $(-1)^{ab}$.
Only $b=-a$ contributes to this component, with sign $(-1)^a$, so
\begin{equation}\label{eq:external-inverse-component}
\sum_{a,i,j}(-1)^a
\bigl(g^{\mathcal U}_{-a,j}f^{\mathcal U}_{a,i}\bigr)
\otimes
\bigl(g^{\mathcal V}_{-a,j}f^{\mathcal V}_{a,i}\bigr)
=1_P\otimes1_Q.
\end{equation}

Reduce both sides of \eqref{eq:external-inverse-component} modulo the Jacobson radicals by applying the quotient map
\[
E_P\otimes_{\Bbbk} E_Q\longrightarrow
\bigl(E_P/\operatorname{rad}E_P\bigr)
\otimes_{\Bbbk}
\bigl(E_Q/\operatorname{rad}E_Q\bigr).
\]
The image of $1_P\otimes1_Q$ is nonzero because both factors have nonzero images and $\Bbbk$ is a field.
At least one summand on the left therefore has nonzero image.
For its triple $(a,i,j)$, both composites
\[
c_P=g^{\mathcal U}_{-a,j}f^{\mathcal U}_{a,i},
\qquad
c_Q=g^{\mathcal V}_{-a,j}f^{\mathcal V}_{a,i}
\]
have nonzero images in the division algebras $E_P/\operatorname{rad}E_P$ and $E_Q/\operatorname{rad}E_Q$, respectively.
Thus $c_P$ and $c_Q$ are units in $E_P$ and $E_Q$.

In the homotopy categories of perfect modules, the selected components give maps
\[
P\xrightarrow{\,f^{\mathcal U}_{a,i}\,}P'[a],
\qquad
Q\xrightarrow{\,f^{\mathcal V}_{a,i}\,}Q'[-a].
\]
Their left inverses are $c_P^{-1}g^{\mathcal U}_{-a,j}[a]$ and $c_Q^{-1}g^{\mathcal V}_{-a,j}[-a]$, respectively.
Each source is therefore a nonzero direct summand of an indecomposable target, so both maps are isomorphisms.
\end{proof}

\begin{lemma}[Connected categories of dimension zero]\label{lem:connected-zero-cy}
Let $\Bbbk$ be a field, and let $\mathcal D$ be a smooth proper weak $0$-Calabi--Yau $\Bbbk$-linear dg category with $\HH^0(\mathcal D)=\Bbbk$.
Then $\mathcal D$ is Morita equivalent to a finite-dimensional central simple $\Bbbk$-algebra.
\end{lemma}

\begin{proof}
The Hom-finite idempotent-complete category $H^0(\mathcal D)$ is Krull--Schmidt.
Choose a nonzero indecomposable object $X$.
For an indecomposable object $Y$ and a nonzero morphism $f\colon X\to Y$ in $H^0(\mathcal D)$, Yoneda gives a nonzero bimodule morphism
\[
\mu_f\colon\mathcal D(Y,-)\otimes_{\Bbbk}\mathcal D(-,X)
\longrightarrow\Delta_{\mathcal D},
\qquad
u\otimes v\longmapsto ufv.
\]
For $\mathcal D^e=\mathcal D^\op\otimes_{\Bbbk}\mathcal D$, the source is representable and $\Delta_{\mathcal D}$ is perfect by smoothness.
The weak $0$-Calabi--Yau structures on $\mathcal D$ and $\mathcal D^\op$ make $\Perf(\mathcal D^e)$ weakly $0$-Calabi--Yau.
Nondegeneracy of the Serre pairing, applied to $\mu_f\ne0$ as in the proof of Lemma~\ref{lem:diagonal-injective}, gives a morphism in $H^0\Perf(\mathcal D^e)$
\[
g\colon\Delta_{\mathcal D}\longrightarrow
\mathcal D(Y,-)\otimes_{\Bbbk}\mathcal D(-,X),
\qquad
\Tr_{\Delta_{\mathcal D}}(\mu_fg)\ne0.
\]
Since the degree-zero endomorphism algebra of $\Delta_{\mathcal D}$ is $\HH^0(\mathcal D)=\Bbbk$, the composite $\mu_fg$ is a nonzero scalar multiple of the identity.
After rescaling $g$, we have $\mu_fg=1_{\Delta_{\mathcal D}}$.

Evaluating this identity at $(X,X)$ and applying the K\"unneth formula expresses $1_X$ as a finite sum
\[
1_X=\sum_j h_jf[i_j]a_j,
\qquad
a_j\colon X\longrightarrow X[i_j],
\qquad
h_j\colon Y[i_j]\longrightarrow X.
\]
The algebra $\End_{H^0(\mathcal D)}(X)$ is local, so one summand is invertible.
Its first arrow $a_j$ is a split monomorphism into the indecomposable object $X[i_j]$, hence an isomorphism.
Since $a_j$ is invertible, $f[i_j]$ is also a split monomorphism.
Its target $Y[i_j]$ is indecomposable, so $f[i_j]$, and hence $f$, is an isomorphism.
In particular, $\End_{H^0(\mathcal D)}(X)$ is a division algebra.
Applying the argument to morphisms $X\to X[i]$ also gives $\Ext^i_{\mathcal D}(X,X)=0$ for $i\ne0$: an isomorphism $X\simeq X[i]$ with $i\ne0$ would give nonzero self-morphisms in infinitely many degrees, contrary to properness.

Now take $f=1_X$.
Evaluating the resulting splitting of $\Delta_{\mathcal D}$ at $(Z,-)$ shows that, for every object $Z$, the right module $\mathcal D(-,Z)$ is a retract of
\[
\mathcal D(X,Z)\otimes_{\Bbbk}\mathcal D(-,X).
\]
Properness makes $\mathcal D(X,Z)$ perfect over $\Bbbk$, so $X$ split-generates $\mathcal D$.
Its dg endomorphism algebra is quasi-isomorphic by truncation to the finite-dimensional division algebra $\End_{H^0(\mathcal D)}(X)$.
Morita invariance identifies the center of this algebra with $\HH^0(\mathcal D)=\Bbbk$, so it is central simple over $\Bbbk$.
\end{proof}

\begin{proof}[Proof of Theorem~\ref{thm:tensor-factors-general}]
Consider first a product with two factors $\mathcal A$ and $\mathcal B$.
Both are smooth and proper by Lemma~\ref{lem:tensor-finiteness}.
Since their morphism complexes are perfect over $\Bbbk$, the dual of the product diagonal is $\Delta_{\mathcal A}^{\vee}\boxtimes\Delta_{\mathcal B}^{\vee}$.
The weak Calabi--Yau structure on the product therefore gives an isomorphism
\begin{equation}\label{eq:tensor-serre-bimodule}
\Delta_{\mathcal A}^{\vee}\boxtimes\Delta_{\mathcal B}^{\vee}
\simeq
(\Delta_{\mathcal A}\boxtimes\Delta_{\mathcal B})[d].
\end{equation}
Suppose first that both diagonals are indecomposable.
For a smooth proper category, the Serre bimodule is perfect and invertible under composition \cite[Proposition~3.4 and Theorem~4.5]{17}.
Composition with it therefore defines an equivalence on perfect bimodules that sends the diagonal to the Serre bimodule.
In particular, the Serre bimodules of $\mathcal A$ and $\mathcal B$ are also indecomposable.
Placing the shift $[d]$ on one factor, we can apply Lemma~\ref{lem:external-cancellation} in the proper categories $\mathcal A^e$ and $\mathcal B^e$ to obtain
\[
\Delta_{\mathcal A}^{\vee}\simeq\Delta_{\mathcal A}[a],\qquad
\Delta_{\mathcal B}^{\vee}\simeq\Delta_{\mathcal B}[b],\qquad a+b=d.
\]
These bimodule isomorphisms define weak Calabi--Yau structures on the factors.
Their dimensions are unique by properness, as observed in \S~\ref{subsec:serre-structures}.

For general factors, Lemma~\ref{lem:central-decomposition} gives orthogonal decompositions
\[
\mathcal A\simeq\bigoplus_i\mathcal A_i,\qquad
\mathcal B\simeq\bigoplus_j\mathcal B_j
\]
with nonzero smooth proper summands and indecomposable diagonals.
Each product $\mathcal A_i\otimes_{\Bbbk}\mathcal B_j$ is nonzero and inherits the weak $d$-Calabi--Yau structure.
By the indecomposable case, its factors have dimensions $a_{ij},b_{ij}$ with $a_{ij}+b_{ij}=d$.
Uniqueness of dimension for $\mathcal A_i$ makes $a_{ij}$ independent of $j$, and likewise $b_{ij}$ is independent of $i$.
Write these dimensions as $a_i,b_j$.
Since $a_i+b_j=d$ for every pair $(i,j)$, all the $a_i$ agree and all the $b_j$ agree.
Taking direct sums of the bimodule isomorphisms over the orthogonal summands gives the required structures on $\mathcal A$ and $\mathcal B$.

Induction on the number of factors proves~(i).
By the graded algebra K\"unneth isomorphism \eqref{eq:tensor-hh}, taking external products with the identity classes of the other factors embeds $\HH^*(\mathcal A_i)$ in $\HH^*(\C)$.
If $\HH^q(\C)=0$ for $q<0$, the same vanishing holds for every factor.
Since $\mathcal A_i\ne0$, the identity of its diagonal is nonzero in $\HH^0(\mathcal A_i)$, and \eqref{eq:hh-serre} gives
\[
\HH^{2d_i}(\mathcal A_i)\simeq\HH^0(\mathcal A_i)^\vee\ne0.
\]
Consequently $d_i\ge0$, which proves~(ii).

If also $\HH^0(\C)=\Bbbk$, taking degree zero in these injections gives $\HH^0(\mathcal A_i)=\Bbbk$ for every $i$.
By Lemma~\ref{lem:connected-zero-cy}, a factor of dimension zero is Morita equivalent to a finite-dimensional central simple $\Bbbk$-algebra.
All remaining factors have positive integral dimension, so their number is at most $d$.
This proves~(iii).
\end{proof}

\begin{corollary}\label{cor:tensor-characteristic-zero}
Let $\Bbbk$ be a field of characteristic zero, and let $\C\ne0$ be a smooth proper weak $d$-Calabi--Yau $\Bbbk$-linear dg category.
Suppose that
\[
\C\simeq\mathcal A_1\otimes_{\Bbbk}\cdots\otimes_{\Bbbk}\mathcal A_r
\]
with every $\mathcal A_i$ nonzero.
Then each $\mathcal A_i$ is smooth and proper and admits a weak $d_i$-Calabi--Yau structure for a unique integer $d_i\ge0$, with $d_1+\cdots+d_r=d$.
If $\HH^0(\C)=\Bbbk$, at most $d$ factors fail to be Morita equivalent to a finite-dimensional central simple $\Bbbk$-algebra.
\end{corollary}

\begin{proof}
Theorem~\ref{thm:dimension}\ref{itm:cy-charzero-support} gives $\HH^q(\C)=0$ for $q<0$, so all the conclusions follow from Theorem~\ref{thm:tensor-factors-general}.
This also proves Theorem~\ref{thm:tensor}.
\end{proof}

\begin{remark}
In positive characteristic, parts~\textup{(ii)}--\textup{(iii)} of Theorem~\ref{thm:tensor-factors-general} apply under the hypothesis $\HH^q(\C)=0$ for $q<0$.
For the geometric applications below, the required Hochschild vanishing follows from direct calculations.
\end{remark}

\begin{corollary}\label{cor:tensor-one}
Let $\Bbbk$ be algebraically closed, and let $\C$ be a connected smooth proper weak $1$-Calabi--Yau $\Bbbk$-linear dg category with $\HH^q(\C)=0$ for $q<0$.
Then $\C$ is geometrically tensor indecomposable.
\end{corollary}

\begin{proof}
By Theorem~\ref{thm:tensor-factors-general}, in any decomposition into two nonzero factors, at least one factor is Morita equivalent to a finite-dimensional central simple $\Bbbk$-algebra.
Since $\Bbbk$ is algebraically closed, that factor is Morita equivalent to $\Bbbk$.
\end{proof}

\subsection{Numerical criteria for geometric tensor indecomposability}\label{subsec:numerical-criteria}

For the rest of this section, $\Bbbk$ is algebraically closed.
If a connected smooth proper weak $d$-Calabi--Yau category $\C$ satisfies $\HH^q(\C)=0$ for $q<0$, then \eqref{eq:hh-serre} gives
\begin{equation}\label{eq:connected-hh-endpoints}
\HH^q(\C)=0\quad(q\notin[0,2d]),\qquad
\HH^0(\C)\simeq\Bbbk\simeq\HH^{2d}(\C).
\end{equation}
We use these bounds and the K\"unneth formula \eqref{eq:tensor-hh} to constrain the Hochschild groups of possible tensor factors.

\begin{proposition}\label{prop:tensor-k3}
Let $\C$ be a connected smooth proper weak $2$-Calabi--Yau category over $\Bbbk$.
If
\[
\HH^q(\C)=0\quad(q<0),\qquad
\HH^1(\C)=0,\qquad \dim_{\Bbbk}\HH^2(\C)\ne2,
\]
then $\C$ is geometrically tensor indecomposable.
\end{proposition}

\begin{proof}
Suppose that $\C\simeq\mathcal A\otimes_{\Bbbk}\mathcal B$ with neither factor equivalent to $\Perf(\Bbbk)$.
By Theorem~\ref{thm:tensor-factors-general} and Lemma~\ref{lem:connected-zero-cy}, the factors are connected and have positive Calabi--Yau dimensions whose sum is two, so both dimensions are one.
Taking external products with the identity class of the other factor embeds $\HH^*(\mathcal A)$ and $\HH^*(\mathcal B)$ in $\HH^*(\C)$.
Thus both factors have vanishing Hochschild cohomology in negative degrees and in degree one.
Equation~\eqref{eq:connected-hh-endpoints} gives $\HH^2(\mathcal A)\simeq\Bbbk\simeq\HH^2(\mathcal B)$.
Only bidegrees $(2,0)$ and $(0,2)$ contribute to degree two in \eqref{eq:tensor-hh}, and each contributes a copy of $\Bbbk$, contrary to the hypothesis.
\end{proof}

\begin{corollary}\label{cor:tensor-k3-characteristic-zero}
Let $\Bbbk$ be an algebraically closed field of characteristic zero, and let $\C$ be a connected smooth proper weak $2$-Calabi--Yau $\Bbbk$-linear dg category.
If
\[
\HH^1(\C)=0,\qquad\dim_{\Bbbk}\HH^2(\C)\ne2,
\]
then $\C$ is geometrically tensor indecomposable.
\end{corollary}

\begin{proof}
Theorem~\ref{thm:dimension}\ref{itm:cy-charzero-support} gives $\HH^q(\C)=0$ for $q<0$, so Proposition~\ref{prop:tensor-k3} applies.
\end{proof}

We return to an arbitrary algebraically closed field $\Bbbk$ and consider odd Calabi--Yau dimension.
Serre duality gives a criterion involving only the odd-degree Hochschild cohomology.

\begin{proposition}\label{prop:tensor-odd}
Let $d>0$ be odd, and let $\C$ be a connected smooth proper weak $d$-Calabi--Yau category over $\Bbbk$.
If
\[
\HH^d(\C)\ne0,\qquad
\HH^q(\C)=0\quad\text{for every odd }q\ne d,
\]
then $\C$ is geometrically tensor indecomposable.
\end{proposition}

\begin{proof}
Suppose that $\C\simeq\mathcal A\otimes_{\Bbbk}\mathcal B$ with neither factor equivalent to $\Perf(\Bbbk)$.
Theorem~\ref{thm:tensor-factors-general} gives smooth proper factors of Calabi--Yau dimensions $a,b$ with $a+b=d$.
Taking external products with the identity class of the other factor embeds $\HH^0(\mathcal A)$ and $\HH^0(\mathcal B)$ in $\HH^0(\C)=\Bbbk$, so both factors are connected.
Lemma~\ref{lem:connected-zero-cy} then gives $a\ne0$ and $b\ne0$.
If $\HH^q(\mathcal A)\ne0$ for some odd $q$, taking the external product with $1\in\HH^0(\mathcal B)$ embeds this group in $\HH^q(\C)$, so $q=d$.
Duality in \eqref{eq:hh-serre} then gives
\[
\HH^{2a-d}(\mathcal A)\ne0.
\]
The degree $2a-d$ is odd and differs from $d$, since $b\ne0$.
Taking the external product with $1\in\HH^0(\mathcal B)$ gives $\HH^{2a-d}(\C)\ne0$, contrary to the hypothesis.
Thus $\HH^*(\mathcal A)$ is concentrated in even degrees, and the same argument applies to $\mathcal B$.
By \eqref{eq:tensor-hh}, $\HH^*(\C)$ would also be concentrated in even degrees, contrary to $\HH^d(\C)\ne0$.
\end{proof}

\subsection{Examples from algebraic geometry}\label{subsec:algebraic-geometry}

For a smooth projective complex variety $X$, write $\HH_*(X)$ and $\HH^*(X)$ for the Hochschild invariants of $\Perf(X)$.
The diagonal description
\[
\HH^j(X)\simeq\Ext^j_{X\times X}(\mathcal O_\Delta,\mathcal O_\Delta),
\]
where $\Delta\subset X\times X$ is the diagonal, gives $\HH^j(X)=0$ for $j<0$.
By the Hochschild--Kostant--Rosenberg theorem \cite{16}, we have isomorphisms of graded vector spaces
\begin{equation}\label{eq:tensor-hkr}
\HH_i(X)\simeq\bigoplus_{p-q=i}H^q(X,\Omega_X^p),\qquad
\HH^j(X)\simeq\bigoplus_{p+q=j}H^q(X,\wedge^pT_X).
\end{equation}

\begin{corollary}\label{cor:tensor-k3}
If $S$ is a complex projective K3 surface, then $\Perf(S)$ is geometrically tensor indecomposable.
\end{corollary}

\begin{proof}
The category $\Perf(S)$ is smooth, proper, and weakly $2$-Calabi--Yau.
Contraction with a holomorphic symplectic form identifies $T_S$ with $\Omega_S^1$.
The K3 Hodge numbers and \eqref{eq:tensor-hkr} give the Hochschild cohomology dimensions
\[
(1,0,22,0,1)
\]
in degrees $0,1,2,3,4$, respectively, and all other groups vanish.
In particular, $\HH^0(S)=\mathbb C$, $\HH^1(S)=0$, and $\dim\HH^2(S)=22\ne2$, so Proposition~\ref{prop:tensor-k3} applies.
\end{proof}

For a smooth complex cubic fourfold or cubic sevenfold $X$ of dimension $N$, consider its residual category
\[
\mathcal A_X=
\langle\mathcal O_X,\mathcal O_X(1),\ldots,\mathcal O_X(N-2)\rangle^\perp.
\]
The right orthogonal consists of objects $F$ for which $\RHom_X(\mathcal O_X(j),F)=0$ for every $0\le j\le N-2$.
Kuznetsov computed the Serre functor of $\mathcal A_X$ and obtained a weak Calabi--Yau structure of dimension two for a fourfold and three for a sevenfold \cite[Corollary~4.1]{5}.
His computation identifies the corresponding bimodules because it treats the functors and their morphisms through their Fourier--Mukai kernels \cite[\S~2.1]{5}.

\begin{corollary}\label{cor:tensor-cubics}
The category $\mathcal A_X$ of a smooth complex cubic fourfold or cubic sevenfold is geometrically tensor indecomposable.
\end{corollary}

\begin{proof}
As admissible subcategories, the residual categories are smooth and proper.
For a cubic fourfold, the only nonzero Hochschild homology groups of $X$ are in degrees $-2,0,2$, with respective dimensions $(1,25,1)$.
By additivity for the semiorthogonal decomposition, the three exceptional objects each contribute one dimension in degree zero, leaving dimensions $(1,22,1)$ for $\mathcal A_X$.
The comparison \eqref{eq:CY-HH-comparison} gives
\[
\HH^j(\mathcal A_X)\simeq\HH_{j-2}(\mathcal A_X)^\vee.
\]
The Hochschild cohomology of $\mathcal A_X$ therefore has dimensions
\[
(1,0,22,0,1)
\]
in degrees $0,1,2,3,4$, respectively, and vanishes in all other degrees.
Thus $\mathcal A_X$ satisfies the hypotheses of Proposition~\ref{prop:tensor-k3} (see also \cite[\S~4.4]{5} for the cubic-fourfold calculation).

For a cubic sevenfold, the off-diagonal Hodge groups lie in total degree seven and therefore contribute only to odd Hochschild homological degrees.
Since $h^{p,p}(X)=1$ for $0\le p\le7$, equation~\eqref{eq:tensor-hkr} gives $\dim\HH_0(X)=8$.
Subtracting the contributions of the six exceptional objects leaves $\dim\HH_0(\mathcal A_X)=2$.
For $X\subset\mathbb P^8$, the Griffiths residue formula recalled in \cite[proof of Corollary~1.5]{14} identifies $H^{5,2}(X)$ with the degree-$3\cdot3-9=0$ component of its Jacobian ring.
This group and its Hodge conjugate $H^{2,5}(X)$ are therefore one-dimensional.
The duality $\HH^j(\mathcal A_X)\simeq\HH_{j-3}(\mathcal A_X)^\vee$ and the calculations $\dim\HH_{-3}(\mathcal A_X)=1$, $\HH_{\pm2}(\mathcal A_X)=0$, and $\dim\HH_0(\mathcal A_X)=2$ give
\[
\HH^0(\mathcal A_X)=\mathbb C,\qquad
\HH^1(\mathcal A_X)=\HH^5(\mathcal A_X)=0,\qquad
\dim\HH^3(\mathcal A_X)=2.
\]
Since $\HH_i(\mathcal A_X)=0$ for every nonzero even $i$, degree three is the only odd degree with nonzero Hochschild cohomology.
Proposition~\ref{prop:tensor-odd} applies.
\end{proof}

\begin{corollary}\label{cor:tensor-threefold}
Let $X$ be a connected smooth projective complex threefold with $\omega_X\simeq\mathcal O_X$ and $H^1(X,\mathcal O_X)=0$.
Then $\Perf(X)$ is geometrically tensor indecomposable.
\end{corollary}

\begin{proof}
A volume form defines a weak $3$-Calabi--Yau structure and identifies $T_X$ with $\Omega_X^2$ by contraction.
Since $H^1(X,\mathcal O_X)=0$ and the canonical bundle is trivial, Serre duality implies $H^2(X,\mathcal O_X)=0$.
By Hodge symmetry, $H^0(X,\Omega_X^2)=0$, and hence
\[
\HH^1(X)=H^1(X,\mathcal O_X)\oplus H^0(X,T_X)=0.
\]
Duality in \eqref{eq:hh-serre} implies $\HH^5(X)=0$ as well.
Since $X$ is connected, $\HH^0(X)=\mathbb C$, and \eqref{eq:CY-HH-comparison} together with \eqref{eq:tensor-hkr} gives
\[
\dim\HH^3(X)=\dim\HH_0(X)
=\sum_{p=0}^{3}h^{p,p}(X)>0.
\]
Equation~\eqref{eq:tensor-hkr} also gives $\HH^q(X)=0$ outside $[0,6]$, so Proposition~\ref{prop:tensor-odd} applies.
\end{proof}

The same criterion applies to every smooth complex Calabi--Yau complete intersection $X$ of positive odd dimension $d$ in projective space.
By the Lefschetz theorem and Poincar\'e duality, its Hodge groups lie on the diagonal and the middle antidiagonal.
Contraction with a volume form identifies $H^q(X,\Omega_X^p)$ with the summand $H^q(X,\wedge^{d-p}T_X)$ of $\HH^{d-p+q}(X)$ in \eqref{eq:tensor-hkr}.
On the diagonal this degree is $d$, and on the middle antidiagonal it is $2q$.
Since the diagonal contribution is nonzero, Proposition~\ref{prop:tensor-odd} applies.

\subsection{Irreducible holomorphic symplectic manifolds}\label{subsec:holomorphic-symplectic}

For a connected smooth proper weak $d$-Calabi--Yau category $\C$ over $\Bbbk$, with $d>0$, choose an isomorphism $\lambda\colon\HH^{2d}(\C)\simeq\Bbbk$.
The polynomial map $x\mapsto\lambda(x^d)$ on $\HH^2(\C)$ is homogeneous of degree $d$.
A tensor decomposition constrains how this polynomial can factor.

\begin{proposition}\label{prop:tensor-quadratic}
Let $\C$ be a connected smooth proper weak $2n$-Calabi--Yau category over $\Bbbk$, with $n>0$, $\HH^q(\C)=0$ for $q<0$, and $\HH^1(\C)=0$.
Suppose that there exist an irreducible homogeneous quadratic polynomial $Q_\C\colon\HH^2(\C)\to\Bbbk$, an isomorphism $\lambda\colon\HH^{4n}(\C)\simeq\Bbbk$, and a scalar $c\in\Bbbk^\times$ such that
\begin{equation}\label{eq:tensor-quadratic}
\lambda(x^{2n})=c\,Q_\C(x)^n
\end{equation}
as polynomials on $\HH^2(\C)$.
Then $\C$ is geometrically tensor indecomposable.
\end{proposition}

\begin{proof}
Suppose that $\C\simeq\mathcal A\otimes_{\Bbbk}\mathcal B$ with neither factor equivalent to $\Perf(\Bbbk)$.
By Theorem~\ref{thm:tensor-factors-general} and Lemma~\ref{lem:connected-zero-cy}, the factors are connected and have positive Calabi--Yau dimensions $a,b$ with $a+b=2n$.
Taking external products with the identity class of the other factor embeds their Hochschild cohomology in $\HH^*(\C)$, so both factors have vanishing Hochschild cohomology in negative degrees and in degree one.
The K\"unneth formula therefore gives
\[
\HH^2(\C)=\HH^2(\mathcal A)\oplus\HH^2(\mathcal B).
\]
Choose generators of the one-dimensional groups $\HH^{2a}(\mathcal A)$ and $\HH^{2b}(\mathcal B)$ so that their external product maps to $1$ under $\lambda$.
For $u\in\HH^2(\mathcal A)$ and $w\in\HH^2(\mathcal B)$, let $f(u)$ and $g(w)$ be the scalars expressing $u^a$ and $w^b$ as multiples of the respective generators.
Then $f$ and $g$ are homogeneous of degrees $a$ and $b$, respectively.
In the expansion of $(u+w)^{a+b}$, only the term $\binom{a+b}{a}u^aw^b$ can survive, since every other term exceeds the highest Hochschild degree in one factor by \eqref{eq:connected-hh-endpoints}.
If the binomial coefficient vanished in $\Bbbk$, equation~\eqref{eq:tensor-quadratic} would force $Q_\C^n=0$, a contradiction.
After rescaling one generator to absorb the nonzero coefficient and the scalar $c$, we obtain
\begin{equation}\label{eq:tensor-polynomial-product}
Q_\C(u+w)^n=f(u)g(w).
\end{equation}
The polynomial $Q_\C^n$ is nonzero, so $f$ and $g$ are nonzero.
Their degrees $a,b$ are positive, so both are nonconstant.
Unique factorization in $\operatorname{Sym}(\HH^2(\C)^\vee)$ now shows that $Q_\C$ divides both $f$ and $g$.
Degrees in each variable add under multiplication, so $Q_\C\mid f(u)$ implies that $Q_\C$ is independent of $w$.
The divisibility $Q_\C\mid g(w)$ likewise makes it independent of $u$.
Thus $Q_\C$ would be constant, contrary to its degree.
\end{proof}

\begin{corollary}\label{cor:tensor-ihs}
If $X$ is a complex projective irreducible holomorphic symplectic manifold, then $\Perf(X)$ is geometrically tensor indecomposable.
\end{corollary}

\begin{proof}
Write $\dim X=2n$.
The $n$th power of a holomorphic symplectic form is a volume form and thus defines a weak $2n$-Calabi--Yau structure.
We apply the multiplicative Hochschild--Kostant--Rosenberg isomorphism modified by the square root of the Todd class \cite[Corollary~1.5]{15}, then take exterior powers of the symplectic identification $T_X\simeq\Omega_X^1$.
Together with the Hodge decomposition, these maps give an isomorphism of graded algebras
\begin{equation}\label{eq:tensor-hkr-ring}
\HH^*(X)\simeq
\bigoplus_{p,q}H^q(X,\wedge^pT_X)
\simeq\bigoplus_{p,q}H^q(X,\Omega_X^p)
\simeq H^*(X,\mathbb C),
\end{equation}
where the degree in the middle sums is $p+q$.
In particular, $\HH^q(X)=0$ for $q<0$.
Since $X$ is connected and simply connected, this also gives $\HH^0(X)=\mathbb C$ and $\HH^1(X)=0$.
Choose $\lambda$ by transporting integration over $X$ through \eqref{eq:tensor-hkr-ring}.

Let $Q_X\colon H^2(X,\mathbb C)\to\mathbb C$ be the Beauville--Bogomolov quadratic form.
It is nondegenerate and satisfies the Beauville--Bogomolov--Fujiki relation
\[
\int_X\alpha^{2n}=c_XQ_X(\alpha)^n,
\qquad \alpha\in H^2(X,\mathbb C),\quad c_X\ne0;
\]
see \cite[Lemma~4.8 and its proof]{16} for the corresponding Hochschild formulation under \eqref{eq:tensor-hkr-ring}.
Via \eqref{eq:tensor-hkr-ring}, the form $Q_X$ defines a quadratic form $Q_\C$ satisfying \eqref{eq:tensor-quadratic} for $\C=\Perf(X)$, with $c=c_X$.
Its rank is $b_2(X)$.
The classes of a holomorphic symplectic form, its complex conjugate, and an ample divisor lie in $H^{2,0}(X)$, $H^{0,2}(X)$, and $H^{1,1}(X)$, respectively.
They are nonzero and belong to distinct Hodge summands, so $b_2(X)\ge3$.
A product of two linear forms has rank at most two; hence $Q_\C$ is irreducible, and Proposition~\ref{prop:tensor-quadratic} applies.
\end{proof}

\bibliographystyle{alpha}
\bibliography{no_negative_cy}
\end{document}